\documentclass[10pt]{article}
\usepackage{amssymb}
\usepackage{epsfig}
\usepackage{amsmath}
\usepackage{amsfonts}
\usepackage{amsthm}
\usepackage{pgf,tikz}
\usepackage{enumerate}
\usepackage{cite}
\usepackage[colorlinks=true, linkcolor=black, citecolor=black, urlcolor=black]{hyperref}

 \usepackage{soul} 

\newtheorem{theorem}{\sc Theorem}[section]
\newtheorem{proposition}[theorem]{\sc Proposition}
\newtheorem{lemma}[theorem]{\sc Lemma}
\newtheorem{definition}[theorem]{\sc Definition}
\newtheorem{remark}[theorem]{\sc Remark}

\newtheorem{example}[theorem]{\sc Example}

\def\qed{\hbox to 0pt{}\hfill$\rlap{$\sqcap$}\sqcup$\medbreak}
\numberwithin{equation}{section}

\title{Carath\'eodory--Filippov solutions for discontinuous equations with nonlinear boundary conditions}

\author{Paula Vázquez-García}

\date{}
\begin{document}
 \maketitle

\begin{center}  {CITMAga \& Departamento de Estat\'{\i}stica, An\'alise Matem\'atica e Optimizaci\'on, \\ Universidade de Santiago de Compostela, \\ 15782, Facultade de Matem\'aticas, Campus Vida, Santiago, Spain.}
\end{center}

\medbreak

\abstract{We study second-order ordinary differential equations whose right-hand side may be discontinuous with respect to all its variables, coupled with two general families of nonlinear boundary conditions which include, among others, the periodic, Dirichlet, Neumann and Sturm--Liouville conditions. In the presence of a well-ordered pair of lower and upper solutions satisfying a Nagumo condition, we prove the existence of the least and the greatest Carath\'eodory--Filippov solutions between them, thus extending previous results for Robin boundary conditions. To this end, we first obtain extremal solutions of the associated differential inclusions by means of shooting arguments, and then we impose local transversality conditions on the discontinuity sets of the nonlinearity, which may depend jointly on the time, the state and its derivative, ensuring that these Filippov solutions are also Carath\'eodory solutions. We also provide illustrative examples and an extension to functional differential equations with functional boundary conditions.}

\medbreak

\noindent     \textit{MSC 2020}: 34A36, 34A60, 34B15.

\medbreak

\noindent     \textit{Keywords and phrases:} Discontinuous differential equations; Boundary value problems; Nonlinear boundary conditions; Transversality conditions; Carathéodory solutions; Filippov solutions.

\section{Introduction}\label{sec:int}

We will consider two different problems with nonlinear boundary conditions. The first problem is the following 
\begin{equation}\tag{$P_1$}\label{P1}
    \left\{
    \begin{array}{lll}
   -x''(t)=f(t,x(t),x'(t)) \quad \text{for a.a. $t \in I=[a,b],$}\\ 
   k(x(a),x(b),x'(a),x'(b))=0, \\
   x(b)=h(x(a)),
   \end{array}
   \right.
\end{equation}
where $h:\mathbb{R}\rightarrow\mathbb{R}$ is continuous and nondecreasing, and $k:\mathbb{R}^4\rightarrow\mathbb{R}$ is continuous and satisfies that, for all $x,y,z,w\in\mathbb R$,
\begin{equation}\label{condK}
k(x,y,\cdot,w)\,\,\, \text {is nondecreasing}\quad \text{and} \quad k(x,y,z,\cdot) \, \, \,\text{is nonincreasing}.
\end{equation}
We note that problem \eqref{P1} includes, as a particular case, the periodic boundary conditions, but not the Robin ones.

The second problem we will address, which contains the Robin boundary conditions, is the following 
\begin{equation}\tag{$P_2$}\label{P2}
    \left\{
    \begin{array}{lll}
  -x''(t)=f(t,x(t),x'(t)) \quad \text{for a.a. $t \in I=[a,b],$}
   \\ p(x(a),x'(a))=0,\\
   q(x(b),x'(b))=0,
   \end{array}
   \right.
\end{equation}
where $p,q:\mathbb{R}^2\rightarrow\mathbb{R}$ are continuous functions such that for each fixed $x$ we have
\begin{equation}\label{condPQ}
y\mapsto p(x,y)\,\,\, \text {is nonincreasing}\quad \text{and} \quad y\mapsto q(x,y) \, \, \,\text{is nondecreasing}.
\end{equation}

The method of lower and upper solutions (see \cite{ch} for a detailed account) has been extensively applied to boundary value problems with nonlinear boundary conditions, see for instance \cite{fh,cp99,lls,cop}. A detailed overview of this method for second-order problems with nonlinear boundary conditions, including both classical and recent results, can be found in \cite{cab}.

We are interested in the existence of extremal solutions for problems \eqref{P1} and \eqref{P2} under weak regularity assumptions on $f$. The existence of extremal solutions between given lower and upper solutions has already been studied in the context of nonlinear boundary conditions (see, for instance, \cite{cp00,fpr,pr3}). However, the discontinuities considered here are of a different nature: we allow discontinuity sets which depend jointly on $t$, $x$ and $x'$, such as the level sets of a time-dependent energy in the example of Section \ref{sec:main}, which do not fit into the framework of \cite{fpr}. Moreover, to the best of our knowledge, extremal Carath\'eodory--Filippov solutions have only been studied in \cite{ropa2}, for Robin boundary conditions.

Here, we follow the approach in \cite{ropa2}, where we studied the case of Robin boundary conditions. First, we replace the differential equation by its Filippov regularization (\cite{fil}), namely
$$-x''(t) \in \bigcap_{\varepsilon>0} \bigcap_{m(N)=0}\overline{\mbox{co}} \, f \left( t, B_{\varepsilon}(x(t),x'(t)) \setminus N \right) \quad \text{for a.a. $t \in I$,}
$$
where $m(N)=0$ means zero Lebesgue measure of $N \subset \mathbb R^2$, $\overline{\mbox{co}}$ stands for the closed convex hull and $B_{\varepsilon}(x,y)$ is the usual open ball centered at $(x,y)$ and radius $\varepsilon$. Then, we prove the existence of extremal solutions of the resulting differential inclusion (i.e., extremal Filippov solutions) between given lower and upper solutions, imposing a Nagumo growth condition between them which will also provide an a priori bound for the derivatives of any solution. Next, we impose a transversality condition on the discontinuity sets of $f$ which guarantees that these Filippov solutions are also Carath\'eodory solutions. 

Transversality conditions of this kind go back to Bressan and Shen \cite{BreSh} for first-order systems, and they have been extended in several directions (see \cite{pr,pmr,pr2}). For second-order equations, Rodr\'iguez-L\'opez and Tomeček \cite{roto} considered discontinuity sets of the form $\tau(t,x)\in A$, which leads to a transversality condition involving the second derivatives of $\tau$. In \cite{ropa2}, we allowed the discontinuity sets to depend also on $x'$, that is, to be of the form $\tau(t,x,x')\in A$, and the corresponding transversality condition, which only involves the gradient of $\tau$, prevents the curve $t\mapsto(t,x(t),x'(t))$ of any Filippov solution from being tangent to the discontinuity surfaces of $f$. This approach forces us to replace the usual Carath\'eodory conditions on $f$ by modified ones, in which measurability with respect to $t$ is required for the lower and upper limits of $f$ rather than for $f$ itself. In this paper, we analyze in more detail how this condition relates to the usual measurability of $f$ with respect to $t$ (see Remark \ref{rem:ii}).

The article is organized as follows. In Section \ref{sec:pre} we include some preliminaries and technical results on differential inclusions. In Section \ref{sec:fili} we state the precise assumptions on $f$, we discuss the relation between condition $(ii)$ and the usual measurability condition with respect to $t$ and we introduce the Filippov regularization of $f$, which leads to two auxiliary differential inclusion problems. Section \ref{sec:inc} is devoted to the existence of extremal solutions for these auxiliary problems. In Section \ref{sec:main} we prove the existence of extremal Carath\'eodory--Filippov solutions for problems \eqref{P1} and \eqref{P2}, and we illustrate our results with an example which can be interpreted as a damped inverted pendulum with discontinuous coefficients. Finally, in Section \ref{sec:fun} we generalize these existence results to the case of functional differential equations with functional boundary conditions, which include, for instance, multipoint and integral boundary conditions.

\section{Preliminaries on differential inclusions}\label{sec:pre}

In this section, we include some previous results and technical lemmas on differential inclusions, which will be useful in the sequel (for a general background on multivalued analysis and differential inclusions, see, for instance, \cite{AuFr,fri}). Let us begin by recalling two key properties of multivalued mappings.

\begin{definition}
	Let $X$ and $Y$ be metric spaces and $F:X\to\mathcal{P}(Y)$ a multivalued mapping.
	\begin{enumerate}
		\item $F$ is upper semicontinuous (u.s.c. for short) at a point $x\in X$ if for every open neighborhood $U$ of $F(x)$, there exists $\varepsilon>0$ such that 
		$F(y)\subset U$ for every $y\in B_\varepsilon(x)$.
		\item $F$ is measurable if for every open subset $V\subset Y$, the inverse image $F^{-1}(V)=\left\{x\in X :F(x)\cap V\neq\emptyset\right\}$ is measurable.
	\end{enumerate}
\end{definition}

We now present a theorem from \cite{pp} on the existence of extremal solutions for the following differential inclusion problem
\begin{equation}
	\label{eqpp}
	-x''\in F(t,x,x') \quad \text{for a.a. $t \in I,$} \quad {\cal B}_a(x)=v_a, \, \, {\cal B}_b(x)=v_b,
\end{equation} 
where $v_a,v_b \in \mathbb R$, and 
$$
{\cal B}_a(x)=c_a x(a)-d_a x'(a), \quad {\cal B}_b(x)=c_b x(b)+d_b x'(b),
$$
where $c_a,c_b,d_a,d_b \ge 0$ and
$c_ac_b+c_ad_b+d_ac_b > 0$.
In this work we will only need the result concerning the Dirichlet boundary conditions, which correspond to the choices $c_a=c_b=1$ and $d_a=d_b=0$.

The theorem relies on the existence of a well-ordered pair of lower and upper solutions for problem \eqref{eqpp}. We say that $\alpha\in W^{2,1}(I)$ is a lower solution of problem \eqref{eqpp} if ${\cal B}_{a}(\alpha)\leq v_a$, ${\cal B}_{b}(\alpha)\leq v_b$ and
	\begin{equation}\label{nlpalpha2}
		-F(t,\alpha(t),\alpha'(t))\cap\left(-\infty,\alpha''(t)\right]\neq\emptyset\quad \text{for a.a. } t\in I.
	\end{equation}
	Similarly, we say that $\beta\in W^{2,1}(I)$ is an upper solution of problem \eqref{eqpp} if ${\cal B}_{a}(\beta)\geq v_a$, ${\cal B}_{b}(\beta)\geq v_b$ and
	\begin{equation}\label{nlpbeta2}-F(t,\beta(t),\beta'(t))\cap\left[\beta''(t),+\infty\right)\neq\emptyset\quad \text{for a.a. } t\in I.
    \end{equation}

\begin{theorem}[{\cite[Theorem 1]{pp}}]
	\label{solF}
    Let $F: I \times \mathbb R^2 \longrightarrow {\cal P}(\mathbb R)$ be a multifunction which assumes convex and compact values and satisfies the following conditions \begin{enumerate}
		\item[(i')] For all $(x,y) \in  {\mathbb R}^2$, $F(\cdot,x,y)$ is measurable;
		\item[(ii')] For a.a. $t \in [a,b]$, $F(t,\cdot,\cdot)$ is upper semicontinuous;
		\item[(iii')] For every $r>0$ there exists $\psi_r \in L^1(I)$ such that for a.a. $t \in I$ and all $(x,y) \in \mathbb R^2$ such that $\max\{|x|, |y|\} \le r$, we have
		$$\|F(t,x,y)\| =\max \{ |z| \, : \, z \in F(t,x,y) \} \le \psi_r(t).$$
	\end{enumerate}
    Assume also that:
	\begin{itemize}
		\item[$(H_0')$] There exist a lower solution $\alpha$ and an upper solution $\beta$ of problem \eqref{eqpp} such that $\alpha\leq\beta$ on $I$ and the following Nagumo condition holds: there exists a function $\theta\in C([0,\infty),(0,\infty))$ such that $||F(t,x,y)||\leq \theta(|y|)$ for a.a. $t\in I$ and $x,y\in\mathbb R$ with $\alpha(t)\leq x \leq \beta(t)$, and for some $M>0$ we have
		\begin{equation}
			\int_{r}^M\dfrac{s}{\theta(s)}\,\,\mathrm{d}s>\max_{t\in I}\beta(t)-\min_{t\in I}\alpha(t),
		\end{equation}

		\noindent
		where $r=\max\left\{|\alpha(b)-\beta(a)|,|\beta(b)-\alpha(a)|\right\}/(b-a)$.
	\end{itemize}
	Then, problem \eqref{eqpp} has the extremal solutions between $\alpha$ and $\beta$, i.e., a pair of solutions $x_*, x^* \in W^{2,1}(I)$ such that $\alpha(t) \le x_*(t) \le x^*(t) \le \beta(t)$ for all $t \in I$ and such that for any solution $x$ between $\alpha$ and $\beta$ we have $x_* \le x \le x^*$ on $I$. Moreover, for every solution $x$ of \eqref{eqpp} such that $x\in[\alpha,\beta]$ we have that $|x'(t)|\leq M$ for all $t\in I$.
\end{theorem}

Notice that the Nagumo condition in $(H_0')$ depends only on $\alpha$, $\beta$, $\theta$ and $M$, and not on the boundary conditions. Moreover, it is inherited by smaller order intervals, as the following remark shows.

\begin{remark}\label{rem:nagu}
If the Nagumo condition in $(H_0')$ holds for $\alpha$ and $\beta$, then it also holds, with the same $\theta$ and $M$, for any pair $\gamma,\delta\in{\cal C}(I)$ such that $\alpha\le\gamma\le\delta\le\beta$ on $I$. Indeed, $\max_{t\in I}\delta(t)-\min_{t\in I}\gamma(t)\le\max_{t\in I}\beta(t)-\min_{t\in I}\alpha(t)$ and, since both $\gamma(b)-\delta(a)$ and $\delta(b)-\gamma(a)$ belong to the interval $[\alpha(b)-\beta(a),\beta(b)-\alpha(a)]$, the constant $r$ corresponding to $\gamma$ and $\delta$ is not greater than the one corresponding to $\alpha$ and $\beta$.
\end{remark}

To close this section of preliminaries, and in order to simplify the proofs in Section \ref{sec:inc}, we establish a compactness result for the solutions lying between $\alpha$ and $\beta$ of a sequence of Dirichlet problems associated with the differential inclusion in \eqref{eqpp}. Notice that the boundary data are allowed to change along the sequence, which is precisely the situation that arises in the shooting arguments of Section \ref{sec:inc}. This lemma is analogous to \cite[Lemma 3.2]{ropa2}, where a similar result was proved for a mixed Neumann--Dirichlet problem.

\begin{lemma}\label{lema:cdrob}
Let $F: I \times \mathbb R^2 \longrightarrow {\cal P}(\mathbb R)$ be a multifunction which assumes convex and compact values and satisfies conditions $(i')$--$(iii')$, and let $\alpha,\beta\in W^{2,1}(I)$, $\alpha\le\beta$ on $I$, satisfy \eqref{nlpalpha2}, \eqref{nlpbeta2} and the Nagumo condition in $(H_0')$. Let $(v_n^a)_{n \in \mathbb N}\subset[\alpha(a),\beta(a)]$ and $(v_n^b)_{n \in \mathbb N}\subset[\alpha(b),\beta(b)]$ and, for each $n\in\mathbb N$, let $x_n\in W^{2,1}(I)$ be a solution of the Dirichlet problem
\begin{equation}\label{dirn}
-x''(t)\in F(t,x(t),x'(t)) \quad \text{for a.a. $t\in I$,} \qquad x(a)=v_n^a, \quad x(b)=v_n^b,
\end{equation}
such that $\alpha\le x_n\le\beta$ on $I$.

Then there exist a subsequence $(x_{n_k})_{k\in\mathbb N}$ and $x_0\in W^{2,1}(I)$ such that $x_{n_k}\to x_0$ in ${\cal C}^1(I)$, $\alpha\le x_0\le\beta$ on $I$, and $x_0$ is a solution of the Dirichlet problem
$$
-x''(t)\in F(t,x(t),x'(t)) \quad \text{for a.a. $t\in I$,} \qquad x(a)=v_0^a, \quad x(b)=v_0^b,
$$
where $v_0^a=\lim_{k\to\infty}v_{n_k}^a$ and $v_0^b=\lim_{k\to\infty}v_{n_k}^b$. Moreover, $|x_n'(t)|\le M$ for all $t\in I$ and all $n\in\mathbb N$.
\begin{proof}
Fix $n\in\mathbb N$. Since $v_n^a\in[\alpha(a),\beta(a)]$ and $v_n^b\in[\alpha(b),\beta(b)]$, the functions $\alpha$ and $\beta$ are lower and upper solutions of \eqref{dirn}, which is a particular case of \eqref{eqpp} with $c_a=c_b=1$ and $d_a=d_b=0$. Since the Nagumo condition in $(H_0')$ does not depend on the boundary conditions, the last part of Theorem \ref{solF} yields $|x_n'(t)|\leq M$ for all $t\in I$.

Taking $r=\max\{\|\alpha\|_\infty,\|\beta\|_\infty,M\}$, condition $(iii')$ yields the existence of a function $\psi_r\in L^1(I)$ such that
\begin{equation}\label{cotaxprim2}
|x_n''(t)|\leq\|F(t,x_n(t),x_n'(t))\|\leq \psi_r(t)\quad \text{for a.a. $t\in I$ and every $n\in\mathbb{N}$}.
\end{equation}
Now, given $t_1,t_2\in I$, $t_1<t_2$, we have that
$$
|x_n'(t_2)-x_n'(t_1)|=\left|\int_{t_1}^{t_2}x_n''(s)\,ds\right|\leq\int_{t_1}^{t_2}\psi_r(s)\,ds,
$$
and
$$
|x_n(t_2)-x_n(t_1)|=\left|\int_{t_1}^{t_2}x_n'(s)\,ds\right| \leq M(t_2-t_1),
$$
for every $n\in\mathbb{N}$. This implies that the sequences $(x'_n)_{n\in\mathbb{N}}$ and $(x_n)_{n\in\mathbb{N}}$ are equicontinuous and, since they are also uniformly bounded (by $M$ and $\max\{\|\alpha\|_\infty,\|\beta\|_\infty\}$, respectively), the Arzel\`a--Ascoli theorem implies that $\{x_n\,:\,n\in\mathbb{N}\}$ is relatively compact in $\mathcal{C}^1(I)$. Hence, there exists $x_0\in\mathcal{C}^1(I)$ such that, up to a subsequence (relabeled as the whole sequence), $x_n\to x_0$ in $\mathcal{C}^1(I)$. In particular, $\alpha\le x_0\le\beta$ on $I$ and
$$
x_0(a)=\lim_{n\to\infty}x_n(a)=\lim_{n\to\infty}v_n^a=v_0^a, \qquad x_0(b)=\lim_{n\to\infty}x_n(b)=\lim_{n\to\infty}v_n^b=v_0^b,
$$
so it only remains to check that $x_0\in W^{2,1}(I)$ and that it satisfies the differential inclusion.

To this end, observe that \eqref{cotaxprim2} implies that the sequence $(x_n'')_{n\in\mathbb{N}}$ is uniformly integrable in $I$, so the Dunford--Pettis theorem ensures that, up to a subsequence, $x_n''\to y$ weakly in $L^1(I)$ for some $y\in L^1(I)$. In particular, for every $t\in I$,
$$
x_0'(t)=\lim_{n\to\infty}x_n'(t)=\lim_{n\to\infty}\left(x_n'(a)+\int_{a}^{t}x_n''(s)\,ds\right)=x_0'(a)+\int_{a}^{t}y(s)\,ds,
$$
so $x_0\in W^{2,1}(I)$, $x_0''=y$ almost everywhere in $I$ and, consequently, $x_n''\to x_0''$ weakly in $L^1(I)$. Hence, Mazur's lemma ensures the existence of a sequence $(u_n)_{n\in\mathbb{N}}$ of the form
$$
u_n=\sum_{k\geq n}\lambda_k^{(n)}x''_k,\quad\lambda_k^{(n)}\geq 0, \quad \lambda_k^{(n)}=0 \ \text{except for finitely many $k$'s}, \quad \sum_{k\geq n}\lambda_k^{(n)}=1,
$$
such that $u_n\to x_0''$ in $L^1(I)$ and, passing to a subsequence if necessary, $u_n(t)\to x_0''(t)$ for a.a. $t\in I$.

Now, fix $t\in I$ such that $F(t,\cdot,\cdot)$ is u.s.c., $u_n(t)\to x_0''(t)$ and $-x_n''(t)\in F(t,x_n(t),x_n'(t))$ for all $n\in\mathbb{N}$, which is the case for a.a. $t\in I$. Let $\varepsilon>0$ and consider the compact interval $K_\varepsilon=F(t,x_0(t),x_0'(t))+[-\varepsilon,\varepsilon]$. Since $(x_n(t),x_n'(t))\to(x_0(t),x_0'(t))$ and $F(t,\cdot,\cdot)$ is u.s.c. at $(x_0(t),x_0'(t))$, there exists $N\in\mathbb{N}$ such that
$$
-x_k''(t)\in F(t,x_k(t),x'_k(t)) \subset K_\varepsilon \quad\text{for every $k\geq N$}.
$$
Since $K_\varepsilon$ is convex, we have $-u_k(t)\in K_\varepsilon$ for every $k\geq N$ and, since $K_\varepsilon$ is also closed and $u_n(t)\to x_0''(t)$, we deduce that $-x_0''(t)\in K_\varepsilon$. Since $\varepsilon >0$ was arbitrary and $F(t,x_0(t),x_0'(t))$ is closed, we conclude that $-x_0''(t) \in F(t, x_0(t), x_0'(t))$ for a.a. $t\in I$.
\end{proof}
\end{lemma}
\section{Assumptions and an auxiliary multivalued problem: the Filippov regularization}\label{sec:fili}

Here and henceforth, we assume that $f: I \times \mathbb R^2 \longrightarrow \mathbb R$ satisfies the following conditions:
\begin{enumerate}
\item[$(i)$] For a.a. $t \in I=[a,b]$ there exists a null--measure set $N(t) \subset \mathbb R^2$ such that the restriction of $f(t,\cdot,\cdot)$ to the domain $\mathbb R^2 \setminus N(t)$ is continuous;
\item[$(ii)$] For each fixed $(x,y) \in  {\mathbb R}^2$, the mappings
\begin{equation}
\label{fest}
f_*(\cdot ,x,y)=\liminf_{\underset{(u,v) \not \in N(\cdot )}{(u,v) \to (x,y)}} f(\cdot,u,v) \quad \mbox{and}
 \quad f^*(\cdot,x,y)=\limsup_{\underset{(u,v) \not \in N(\cdot)}{(u,v) \to (x,y)}} f(\cdot,u,v)
 \end{equation}
are measurable;
\item[$(iii)$] For every $r>0$ there exists $\psi_r \in L^1(I)$ such that for a.a. $t \in I$ and all $(x,y) \in \mathbb R^2$ such that $\max\{|x|, |y|\} \le r$, we have $|f(t,x,y)| \le \psi_r(t).$
\end{enumerate}

Before continuing, let us make some remarks on condition $(ii)$. First, it is important to note that it is not equivalent to the usual Carath\'eodory condition which forces the mapping $t\mapsto f(t,x,y)$ to be measurable for every $(x,y)\in\mathbb{R}^2$. In fact, such a condition is not a reasonable condition to impose on points $(x,y) \in N(t)$, because we are precisely interested in letting $N(t)$ contain any kind of discontinuities (see the first example in Section 2 of \cite{ropa2}). Even so, condition $(ii)$ is readily verifiable in most situations of interest, as the following remark shows.

\begin{remark}\label{rem:ii}
Assume that condition $(i)$ holds and that $f(\cdot,x,y)$ is measurable for each $(x,y)\in\mathbb R^2$. Then condition $(ii)$ holds in each of the following situations:
\begin{enumerate}
\item[(a)] for each fixed $(x,y)\in\mathbb R^2$, the set $\{t\in I\,:\,(x,y)\in N(t)\}$ has null measure;
\item[(b)] the set $G=\{(t,x,y)\in I\times\mathbb R^2\,:\,(x,y)\in N(t)\}$ is measurable in $I\times\mathbb R^2$. This is the case, for instance, if $N(t)$ does not depend on $t$, or if $N(t)$ is the union, over the indices $k$ in a countable set ${\cal C}$ such that $t\in[a_k,b_k]$, of the sets $\{(x,y)\in\mathbb R^2\,:\,\tau_k(t,x,y)\in A_k\}$, where $\tau_k:[a_k,b_k]\times\mathbb R^2\to\mathbb R$ are continuous mappings and $A_k\subset\mathbb R$ are Borel sets.
\end{enumerate}
Indeed, in case (a), for each fixed $(x,y)\in\mathbb R^2$ and a.a. $t\in I$ we have $(x,y)\notin N(t)$, so condition $(i)$ and \eqref{fest} imply that $f_*(t,x,y)=f^*(t,x,y)=f(t,x,y)$. Hence, $f_*(\cdot,x,y)$ and $f^*(\cdot,x,y)$ coincide almost everywhere with the measurable function $f(\cdot,x,y)$, so they are measurable.

In case (b), since $N(t)$ has null measure for a.a. $t\in I$, Tonelli's theorem implies that $G$ has null measure in $I\times\mathbb R^2$ and, as a consequence, the set $\{t\in I\,:\,\xi\in N(t)\}$ has null measure for a.a. $\xi\in\mathbb R^2$. Hence, we can choose a countable dense set $D\subset\mathbb R^2$ consisting of such points $\xi$, and then $D\cap N(t)=\emptyset$ for a.a. $t\in I$. For any such $t$ for which, in addition, the restriction of $f(t,\cdot,\cdot)$ to $\mathbb R^2\setminus N(t)$ is continuous, every value $f(t,u,v)$ with $(u,v)\notin N(t)$ is the limit of values $f(t,d_j)$ with $d_j\in D$ and $d_j\to(u,v)$, so
$$
f_*(t,x,y)=\lim_{n\to\infty}\,\inf\left\{f(t,d)\,:\,d\in D,\ 0<\|d-(x,y)\|<1/n\right\}\quad\text{for all $(x,y)\in\mathbb R^2$,}
$$
and analogously for $f^*$, replacing the infimum by the supremum. For each fixed $(x,y)$, the right-hand side is a measurable function of $t$, because it is obtained from the countable family of measurable functions $f(\cdot,d)$, $d\in D$, by means of infima and a limit. Therefore, $f_*(\cdot,x,y)$ and $f^*(\cdot,x,y)$ are measurable.
\end{remark}

To deal with the discontinuities of $f$, we will regularize the problems by considering the well--known Filippov envelope of $f$, defined as the multivalued mapping
\begin{equation}
	\label{fili}
	F(t,x,y)=\bigcap_{\varepsilon>0} \bigcap_{m(N)=0}\overline{\mbox{co}} \, f \left( t, B_{\varepsilon}(x,y) \setminus N \right) \quad \mbox{for a.a. $t \in I$ and all $(x,y) \in\mathbb R^2,$}
\end{equation}
where $m(\cdot)$ represents the Lebesgue measure in $\mathbb{R}^2$, $\overline{\mbox{co}}$ stands for the closed convex hull and $B_{\varepsilon}(x,y)$ denotes the open ball centered at $(x,y)$ of radius $\varepsilon$. 

Although the definition in \eqref{fili} might be complicated to work with without further assumptions on $f$, we proved in \cite{ropa2} a clearer expression for $F(t,x,y)$ under conditions $(i)$ and $(iii)$.
\begin{lemma}[{\cite[Lemma 2.1]{ropa2}}]
\label{lema1}
If $f: I \times \mathbb R^2 \longrightarrow \mathbb R$ satisfies conditions $(i)$ and $(iii)$, then the multivalued mapping $F(t,x,y)$ defined as in \eqref{fili} can be expressed as
\begin{align}
	\label{fili2}
	F(t,x,y) = \left[f_*(t,x,y),f^*(t,x,y)\right],
\end{align}
 for a.a. $t \in I$ and all $(x,y) \in \mathbb R^2$, where $f_*$ and $f^*$ are as in \eqref{fest}. In particular, for a.a. $t \in I$ and all $(x,y) \in \mathbb R^2$, $F(t,x,y)$ is convex and compact.
\end{lemma}

From now on, we will consider the differential inclusion problems 
\begin{equation}\tag{$I_1$}\label{inc1}
    \left\{
    \begin{array}{lll}
   -x''(t)\in F(t,x(t),x'(t)) \quad \text{for a.a. $t \in I=[a,b],$}\\ 
   k(x(a),x(b),x'(a),x'(b))=0, \\
   x(b)=h(x(a)),
   \end{array}
   \right.
\end{equation}
and
\begin{equation}\tag{$I_2$}\label{inc2}
    \left\{
    \begin{array}{lll}
  -x''(t)\in F(t,x(t),x'(t)) \quad \text{for a.a. $t \in I=[a,b],$}
   \\ p(x(a),x'(a))=0,\\
   q(x(b),x'(b))=0,
   \end{array}
   \right.
\end{equation}
where $F$ stands for the Filippov regularization of $f$, and assuming \eqref{condK} and \eqref{condPQ}, respectively.

\bigbreak
 Solutions of problem \eqref{inc1} (respectively, \eqref{inc2}), i.e., functions from $W^{2,1}(I)$ that satisfy the differential inclusion almost everywhere in $I$ and the boundary conditions, are also known as Filippov solutions of problem \eqref{P1} (respectively, \eqref{P2}). Analogously, a Carath\'eodory solution of \eqref{P1} (respectively, \eqref{P2}) is a function $x\in W^{2,1}(I)$ which satisfies the differential equation for a.a. $t\in I$ and the boundary conditions. As has already been pointed out via examples in \cite[Section 2]{ropa2}, there is no a priori relation between Filippov and Carath\'eodory solutions of these problems (see also \cite{spbi} for a detailed comparison of both solution sets). For this reason, as in \cite{ropa2}, we look for Carath\'eodory--Filippov solutions, that is, functions which are simultaneously Carath\'eodory and Filippov solutions. Given $\alpha,\beta\in{\cal C}(I)$ with $\alpha\le\beta$ on $I$, the extremal Carath\'eodory--Filippov solutions between $\alpha$ and $\beta$ are the least and the greatest elements, if they exist, of the set of Carath\'eodory--Filippov solutions $x$ such that $\alpha\le x\le\beta$ on $I$.

The following proposition, which relates the properties of $f$ and $F$, will play a fundamental role when proving the existence of extremal solutions for the differential equations.

\begin{proposition}[{\cite[Proposition 4.1]{ropa2}}]
	\label{proF}
	If $f: I \times \mathbb R^2 \longrightarrow \mathbb R$ satisfies conditions $(i)$, $(ii)$, and $(iii)$, then the multivalued mapping $F(t,x,y)$ defined as in \eqref{fili} is convex and compact valued, and it satisfies the following properties:
	\begin{enumerate}
		\item[(i')] For all $(x,y) \in  {\mathbb R}^2$, $F(\cdot,x,y)$ is measurable;
		\item[(ii')] For a.a. $t \in [a,b]$, $F(t,\cdot,\cdot)$ is upper semicontinuous;
		\item[(iii')] For every $r>0$ there exists $\psi_r \in L^1(I)$ such that for a.a. $t \in I$ and all $(x,y) \in \mathbb R^2$ such that $\max\{|x|, |y|\} \le r$, we have
		$$\|F(t,x,y)\| =\max \{ |z| \, : \, z \in F(t,x,y) \} \le \psi_r(t).$$
	\end{enumerate}
\end{proposition}

\section{Existence results for differential inclusions}\label{sec:inc}

In this section, we will prove the existence of solutions for two auxiliary differential inclusions, involving more general multivalued operators, but with the same boundary conditions as in \eqref{P1} and \eqref{P2}. To do so, we follow an original idea by Cabada and López Pouso \cite{capo} for the existence of at least one solution, which was already adapted in \cite{ropa2} to the context of Theorem \ref{solF} to prove the existence of extremal solutions for the Neumann problem. Here, we adapt this idea to the case of nonlinear boundary conditions. 

We will begin by considering the following differential inclusion problem
\begin{equation}\label{eqpp1}
    \left\{
    \begin{array}{lll}
   -x''(t)\in F(t,x(t),x'(t)) \quad \text{for a.a. $t \in I=[a,b],$}\\ 
   k(x(a),x(b),x'(a),x'(b))=0, \\
   x(b)=h(x(a)),
   \end{array}
   \right.
\end{equation}
where $h:\mathbb{R}\rightarrow\mathbb{R}$ is continuous and nondecreasing, $k:\mathbb{R}^4\rightarrow\mathbb{R}$ is continuous and satisfies \eqref{condK}, and $F:I \times \mathbb R^2 \longrightarrow {\cal P}(\mathbb R)$ is an arbitrary multivalued mapping.

Before stating and proving the existence result for \eqref{eqpp1}, we need to introduce the definition of lower and upper solutions for the same.

\begin{definition}
\label{def:alfainc1}
	We say that $\alpha\in W^{2,1}(I)$ is a lower solution of problem \eqref{eqpp1} if $$k(\alpha(a),\alpha(b),\alpha'(a),\alpha'(b))\geq 0,\quad\alpha(b)=h(\alpha(a)),$$ and
	\begin{equation}\label{alphainc1}
		-F(t,\alpha(t),\alpha'(t))\cap\left(-\infty,\alpha''(t)\right]\neq\emptyset\quad \text{for a.a. } t\in I.
	\end{equation}
	Similarly, we say that $\beta\in W^{2,1}(I)$ is an upper solution of problem \eqref{eqpp1} if $$k(\beta(a),\beta(b),\beta'(a),\beta'(b))\leq 0,\quad\beta(b)=h(\beta(a))$$ and
	\begin{equation}\label{betainc1}-F(t,\beta(t),\beta'(t))\cap\left[\beta''(t),+\infty\right)\neq\emptyset\quad \text{for a.a. } t\in I.
	\end{equation}
\end{definition}

Now, we use Theorem \ref{solF} and Lemma \ref{lema:cdrob} to prove the existence of extremal solutions for \eqref{eqpp1} in the presence of a well--ordered pair of lower and upper solutions for it.

\begin{theorem}\label{teo:inc1}
    Let $F: I \times \mathbb R^2 \longrightarrow {\cal P}(\mathbb R)$ be a multifunction which assumes convex and compact values, and satisfies conditions $(i')$-$(iii')$. Let $h:\mathbb{R}\rightarrow\mathbb{R}$ be continuous and nondecreasing, and let $k:\mathbb{R}^4\rightarrow\mathbb{R}$ be continuous and satisfy \eqref{condK}. Assume also
	\begin{itemize}
		\item[$(H_1')$] There exist a lower solution $\alpha$ and an upper solution $\beta$ of problem \eqref{eqpp1} such that $\alpha\leq\beta$ on $I$ and the following Nagumo condition holds: there exists a function $\theta\in C([0,\infty),(0,\infty))$ such that $||F(t,x,y)||\leq \theta(|y|)$ for a.a. $t\in I$ and $x,y\in\mathbb R$ with $\alpha(t)\leq x \leq \beta(t)$, and for some $M>0$ we have
		\begin{equation}
			\int_{r}^M\dfrac{s}{\theta(s)}\,\,\mathrm{d}s>\max_{t\in I}\beta(t)-\min_{t\in I}\alpha(t),
		\end{equation}
		
		\noindent
		where $r=\max\left\{|\alpha(b)-\beta(a)|,|\beta(b)-\alpha(a)|\right\}/(b-a)$.
	\end{itemize}
	Then, problem \eqref{eqpp1} has the extremal solutions between $\alpha$ and $\beta$, i.e., a pair of solutions $x_*, x^* \in W^{2,1}(I)$ such that $\alpha(t) \le x_*(t) \le x^*(t) \le \beta(t)$ for all $t \in I$ and such that for any solution $x$ between $\alpha$ and $\beta$ we have $x_* \le x \le x^*$ on $I$. Moreover, for every solution $x$ of \eqref{eqpp1} such that $x\in[\alpha,\beta]$ we have that $|x'(t)|\leq M$ for all $t\in I$.
\begin{proof}
    For each $\lambda\in[\alpha(a),\beta(a)]$, consider the Dirichlet problem
     \begin{equation}\tag{$P_\lambda$}\label{plam}
    -x'' \in F(t,x,x'), \,\, t \in I, \quad x(a)=\lambda, \, \, x(b)= h(\lambda).
    \end{equation} 
    Observe that $\alpha(a)\leq\lambda\leq\beta(a)$ and
    $$
    \alpha(b)=h(\alpha(a))\leq h(\lambda) \leq h(\beta(a))=\beta(b),
    $$
    so $\alpha$ and $\beta$ are also lower and upper solutions for \eqref{plam}. Hence, Theorem \ref{solF} ensures the existence of extremal solutions for \eqref{plam} between $\alpha$ and $\beta$, for every $\lambda\in[\alpha(a),\beta(a)]$. Notice that, if $x\in[\alpha,\beta]$ is a solution of $(P_{\beta(a)})$, then $x(a)=\beta(a)$ and $x(b)=h(\beta(a))=\beta(b)$. Hence, since $x\leq \beta$ in $I$, we must have $x'(a)\leq\beta'(a)$ and $x'(b)\geq\beta'(b)$, so condition \eqref{condK} yields
    \begin{equation}\label{kbeta}
    k(x(a),x(b),x'(a),x'(b))\leq k(\beta(a),\beta(b),\beta'(a),\beta'(b))\leq 0, \quad \text{if}\,\, \lambda=\beta(a).
    \end{equation}
    We deduce from \eqref{kbeta} that the set
    $$
    E_*=\{\lambda \in [\alpha(a),\beta(a)] \, : \, \text{$\exists \,\, x \in [\alpha,\beta]$ solution of $(P_{\lambda})$ with $k(x(a),x(b),x'(a),x'(b))\leq0$} \}
    $$
    is not empty and, since it is also bounded, it has an infimum $\lambda_*= \inf E_* \in [\alpha(a),\beta(a)]$. We will now see that the least solution of $(P_{\lambda_*})$ between $\alpha$ and $\beta$, denoted by $x_*$, is also the least solution of \eqref{eqpp1} between $\alpha$ and $\beta$.
        
     To this end, take a sequence $(\lambda_n)_{n \in \mathbb N}\subset E_*$ such that $\lambda_n \to \lambda_*$ and, for each $n\in\mathbb{N}$, let $x_n\in[\alpha,\beta]$ be a solution of $(P_{\lambda_n})$ such that $k(x_n(a),x_n(b),x_n'(a),x_n'(b))\leq0$. By Lemma \ref{lema:cdrob}, passing to a subsequence if necessary, $x_n \to x_0$ in ${\cal C}^1(I)$, where $x_0 \in [\alpha, \beta]$ satisfies the differential inclusion. Moreover, $x_0(a)=\lim_{n\to\infty}\lambda_n=\lambda_*$ and, by the continuity of $h$, $x_0(b)=\lim_{n\to\infty}h(\lambda_n)=h(\lambda_*)$, so $x_0$ is a solution of $(P_{\lambda_*})$. Now, from the continuity of $k$ we get that
    $$k(x_0(a),x_0(b),x_0'(a),x_0'(b))=\lim_{n \to \infty}k(x_n(a),x_n(b),x_n'(a),x_n'(b))\le 0.
    $$
    Since $x_*$ is the least solution of $(P_{\lambda_*})$ between $\alpha$ and $\beta$, we have that $x_*\leq x_0$ in $I$ and, since both functions have the same boundary values, we deduce that $x_*'(a) \le x_0'(a)$ and $x_*'(b) \ge x_0'(b)$. Hence, \eqref{condK} yields
    $$
    k(x_*(a),x_*(b),x_*'(a),x_*'(b))\leq k(x_0(a),x_0(b),x_0'(a),x_0'(b))\leq 0.
    $$
    Let us now see that $k(x_*(a),x_*(b),x_*'(a),x_*'(b))=0$, in which case $x_*$ is a solution of \eqref{eqpp1}. Assume on the contrary that 
    \begin{equation}\label{contr}
    k(x_*(a),x_*(b),x_*'(a),x_*'(b))<0.
    \end{equation}
    Reasoning as in \eqref{kbeta}, we deduce that every solution $x\in[\alpha,\beta]$ of $(P_{\alpha(a)})$ satisfies
    \begin{equation}\label{kalpha}
    k(x(a),x(b),x'(a),x'(b))\geq k(\alpha(a),\alpha(b),\alpha'(a),\alpha'(b))\geq 0, \quad \text{if}\,\, \lambda=\alpha(a),
    \end{equation}
    so, if \eqref{contr} holds, then $\lambda_*>\alpha(a)$. Now, take a sequence $(\lambda_n)_{n\in\mathbb{N}}\subset(\alpha(a),\lambda_*)$ such that $\lambda_n\to\lambda_*$ and observe that, for every $n\in\mathbb{N}$, $\lambda_n\notin E_*$ and $x_*$ is an upper solution for $(P_{\lambda_n})$, since it satisfies the differential inclusion, $x_*(a)=\lambda_*>\lambda_n$ and $x_*(b)=h(\lambda_*)\geq h(\lambda_n)$. Hence, for each $n\in\mathbb{N}$, Theorem \ref{solF} (see also Remark \ref{rem:nagu}) ensures the existence of a solution $x_n\in[\alpha,x_*]$ of $(P_{\lambda_n})$, which satisfies $k(x_n(a),x_n(b),x_n'(a),x_n'(b))>0$ because $\lambda_n\notin E_*$. Now, applying Lemma \ref{lema:cdrob} once again and arguing as before, we deduce that $x_n\to \tilde{x}$ in ${\cal C}^1(I)$ (passing to a subsequence if necessary), where $\tilde{x}\in[\alpha,x_*]$ is a solution of $(P_{\lambda_*})$ such that $k(\tilde{x}(a),\tilde{x}(b),\tilde{x}'(a),\tilde{x}'(b))\geq 0$. Since $\tilde{x}\le x_*$ and $x_*$ is the least solution of $(P_{\lambda_*})$ between $\alpha$ and $\beta$, then $x_*=\tilde{x}$ and
    $$
    k(x_*(a),x_*(b),x_*'(a),x_*'(b))= k(\tilde{x}(a),\tilde{x}(b),\tilde{x}'(a),\tilde{x}'(b))\geq 0,
    $$
    a contradiction with \eqref{contr}. Hence, we must have $k(x_*(a),x_*(b),x_*'(a),x_*'(b))=0$ and therefore $x_*$ is a solution of \eqref{eqpp1}.

    \noindent
    Lastly, let us check that $x_*$ is the least solution of \eqref{eqpp1} between $\alpha$ and $\beta$. If $x\in[\alpha,\beta]$ is a solution of \eqref{eqpp1}, then it is also a solution of $(P_{x(a)})$ with $x(a)\in[\alpha(a),\beta(a)]$, and $x(a)\in E_*$. Hence, $x(a)\geq\lambda_*$ and $x(b)=h(x(a))\geq h(\lambda_*)$, so $x$ is an upper solution for $(P_{\lambda_*})$. Then, Theorem \ref{solF} ensures that $(P_{\lambda_*})$ has a solution $z\in[\alpha,x]$, and therefore $x_*\le z\le x$. 

    To prove the existence of the greatest solution of \eqref{eqpp1}, we apply the same reasoning as before with the greatest solution of $(P_{\lambda^*})$ between $\alpha$ and $\beta$, where $\lambda^*$ is the supremum of the set  
    $$
    E^*=\{\lambda \in [\alpha(a),\beta(a)] \, : \, \text{$\exists \,\, x \in [\alpha,\beta]$ solution of $(P_{\lambda})$ with $k(x(a),x(b),x'(a),x'(b))\geq0$} \}.
    $$
    Notice that \eqref{kalpha} ensures that $E^*\neq\emptyset$, so $\lambda^*$ is well-defined.
    \end{proof}
\end{theorem}

Let us now move onto the following problem 
\begin{equation}\label{eqpp2}
    \left\{
    \begin{array}{lll}
   -x''(t)\in F(t,x(t),x'(t)) \quad \text{for a.a. $t \in I=[a,b],$}\\ 
    p(x(a),x'(a))=0,\\
   q(x(b),x'(b))=0,
   \end{array}
   \right.
\end{equation}
where $p,q:\mathbb{R}^2\rightarrow\mathbb{R}$ are continuous and satisfy \eqref{condPQ}, and $F:I \times \mathbb R^2 \longrightarrow {\cal P}(\mathbb R)$ is again an arbitrary multivalued mapping.

As expected, lower and upper solutions for problem \eqref{eqpp2} are defined as follows.

\begin{definition}
\label{def:alfainc2}
	We say that $\alpha\in W^{2,1}(I)$ is a lower solution of problem \eqref{eqpp2} if $p(\alpha(a),\alpha'(a))\leq 0,$ $q(\alpha(b),\alpha'(b))\leq 0$, and
	\begin{equation}\label{alphainc2}
		-F(t,\alpha(t),\alpha'(t))\cap\left(-\infty,\alpha''(t)\right]\neq\emptyset\quad \text{for a.a. } t\in I.
	\end{equation}
	Similarly, we say that $\beta\in W^{2,1}(I)$ is an upper solution of problem \eqref{eqpp2} if $p(\beta(a),\beta'(a))\geq 0$, $q(\beta(b),\beta'(b))\geq 0 $ and
	\begin{equation}\label{betainc2}-F(t,\beta(t),\beta'(t))\cap\left[\beta''(t),+\infty\right)\neq\emptyset\quad \text{for a.a. } t\in I.
	\end{equation}
\end{definition}

In this case, we need to shoot twice. First, for each $\mu\in\mathbb R$, we consider the mixed problem
\begin{equation}\tag{$M_\mu$}\label{mmu}
-x''(t)\in F(t,x(t),x'(t)) \quad \text{for a.a. $t \in I$,} \quad p(x(a),x'(a))=0, \quad x(b)=\mu,
\end{equation}
which we solve by shooting on the value $x(a)$ in a family of Dirichlet problems, exactly as in the proof of Theorem \ref{teo:inc1}. Then, we shoot on the value $\mu=x(b)$ in order to obtain the boundary condition at $t=b$.

\begin{lemma}\label{lema:mixed}
Let $F: I \times \mathbb R^2 \longrightarrow {\cal P}(\mathbb R)$ be a multifunction which assumes convex and compact values and satisfies conditions $(i')$-$(iii')$, let $p:\mathbb R^2\to\mathbb R$ be a continuous function such that $y\mapsto p(x,y)$ is nonincreasing for each fixed $x\in\mathbb R$, and let $\mu\in\mathbb R$. Assume that $\gamma,\delta\in W^{2,1}(I)$, $\gamma\le\delta$ on $I$, satisfy \eqref{nlpalpha2} and \eqref{nlpbeta2}, respectively, and
$$p(\gamma(a),\gamma'(a))\le 0\le p(\delta(a),\delta'(a)), \qquad \gamma(b)\le\mu\le\delta(b),$$
and that the Nagumo condition in $(H_0')$ holds for $\gamma$ and $\delta$. Then, \eqref{mmu} has the extremal solutions between $\gamma$ and $\delta$.
\begin{proof}
We only prove the existence of the least solution; the greatest one is obtained analogously, replacing the infimum by a supremum and reversing the inequalities. For each $\eta\in[\gamma(a),\delta(a)]$, the functions $\gamma$ and $\delta$ are lower and upper solutions of the Dirichlet problem
\begin{equation}\tag{$P_{\eta,\mu}$}\label{pmueta}
-x'' \in F(t,x,x'), \,\, t \in I, \quad x(a)=\eta, \, \, x(b)=\mu,
\end{equation}
so Theorem \ref{solF} ensures that \eqref{pmueta} has the extremal solutions between $\gamma$ and $\delta$. If $x\in[\gamma,\delta]$ is a solution of $(P_{\gamma(a),\mu})$, then $x'(a)\ge\gamma'(a)$ and therefore $p(x(a),x'(a))\le p(\gamma(a),\gamma'(a))\le0$; analogously, every solution $x\in[\gamma,\delta]$ of $(P_{\delta(a),\mu})$ satisfies $p(x(a),x'(a))\ge p(\delta(a),\delta'(a))\ge0$. In particular, the set
$$E=\{\eta\in[\gamma(a),\delta(a)]\,:\,\text{$\exists\, x\in[\gamma,\delta]$ solution of \eqref{pmueta} with $p(x(a),x'(a))\ge0$}\}$$
contains $\delta(a)$, so $\eta_*=\inf E\in[\gamma(a),\delta(a)]$ is well defined. Let $x_*$ be the least solution of $(P_{\eta_*,\mu})$ between $\gamma$ and $\delta$.

Take $(\eta_n)_{n\in\mathbb N}\subset E$ such that $\eta_n\to\eta_*$ and, for each $n\in\mathbb N$, a solution $x_n\in[\gamma,\delta]$ of $(P_{\eta_n,\mu})$ such that $p(x_n(a),x_n'(a))\ge0$. By Lemma \ref{lema:cdrob}, up to a subsequence, $x_n\to x_0$ in ${\cal C}^1(I)$, where $x_0\in[\gamma,\delta]$ is a solution of $(P_{\eta_*,\mu})$ and, by the continuity of $p$, $p(x_0(a),x_0'(a))\ge0$. Since $x_*\le x_0$ and $x_*(a)=x_0(a)$, we have $x_*'(a)\le x_0'(a)$ and therefore $p(x_*(a),x_*'(a))\ge p(x_0(a),x_0'(a))\ge0$.

Assume, by contradiction, that $p(x_*(a),x_*'(a))>0$. Then $\eta_*>\gamma(a)$. Take a sequence $(\eta_n)_{n\in\mathbb N}\subset(\gamma(a),\eta_*)$ such that $\eta_n\to\eta_*$. For each $n\in\mathbb N$, $x_*$ is an upper solution of $(P_{\eta_n,\mu})$, so Theorem \ref{solF} (see also Remark \ref{rem:nagu}) yields a solution $y_n\in[\gamma,x_*]$ of $(P_{\eta_n,\mu})$, which satisfies $p(y_n(a),y_n'(a))<0$ because $\eta_n\notin E$. Using Lemma \ref{lema:cdrob} again, we obtain a solution $\tilde x\in[\gamma,x_*]$ of $(P_{\eta_*,\mu})$ such that $p(\tilde x(a),\tilde x'(a))\le0$. Since $x_*$ is the least solution of $(P_{\eta_*,\mu})$ between $\gamma$ and $\delta$, we have $\tilde x=x_*$, a contradiction. Hence, $x_*$ is a solution of \eqref{mmu}.

Finally, if $x\in[\gamma,\delta]$ is a solution of \eqref{mmu}, then it is a solution of $(P_{x(a),\mu})$ such that $p(x(a),x'(a))=0$, so $x(a)\in E$ and $x(a)\ge\eta_*$. Thus, $x$ is an upper solution of $(P_{\eta_*,\mu})$, and Theorem \ref{solF} provides a solution $z\in[\gamma,x]$ of $(P_{\eta_*,\mu})$, so $x_*\le z\le x$.
\end{proof}
\end{lemma}

Relying on Lemmas \ref{lema:cdrob} and \ref{lema:mixed}, we arrive at the following result.

\begin{theorem}\label{teo:inc2}
    Let $F: I \times \mathbb R^2 \longrightarrow {\cal P}(\mathbb R)$ be a multifunction which assumes convex and compact values, and satisfies conditions $(i')$-$(iii')$. Let $p,q:\mathbb{R}^2\rightarrow\mathbb{R}$ be continuous functions satisfying \eqref{condPQ}. Assume also that
	\begin{itemize}
		\item[$(H_2')$] There exist a lower solution $\alpha$ and an upper solution $\beta$ of problem \eqref{eqpp2} such that $\alpha\leq\beta$ on $I$ and the following Nagumo condition holds: there exists a function $\theta\in C([0,\infty),(0,\infty))$ such that $||F(t,x,y)||\leq \theta(|y|)$ for a.a. $t\in I$ and $x,y\in\mathbb R$ with $\alpha(t)\leq x \leq \beta(t)$, and for some $M>0$ we have
		\begin{equation}
			\int_{r}^M\dfrac{s}{\theta(s)}\,\,\mathrm{d}s>\max_{t\in I}\beta(t)-\min_{t\in I}\alpha(t),
		\end{equation}
		
		\noindent
		where $r=\max\left\{|\alpha(b)-\beta(a)|,|\beta(b)-\alpha(a)|\right\}/(b-a)$.
	\end{itemize}
	Then, problem \eqref{eqpp2} has the extremal solutions between $\alpha$ and $\beta$, i.e., a pair of solutions $x_*, x^* \in W^{2,1}(I)$ such that $\alpha(t) \le x_*(t) \le x^*(t) \le \beta(t)$ for all $t \in I$ and such that for any solution $x$ between $\alpha$ and $\beta$ we have $x_* \le x \le x^*$ on $I$. Moreover, for every solution $x$ of \eqref{eqpp2} such that $x\in[\alpha,\beta]$ we have that $|x'(t)|\leq M$ for all $t\in I$.
    \begin{proof}
        We will prove the existence of the least solution of problem \eqref{eqpp2}. The proof for the greatest solution is completely analogous, and we omit it.

        For each $\mu\in[\alpha(b),\beta(b)]$, the functions $\alpha$ and $\beta$ satisfy the assumptions of Lemma \ref{lema:mixed}, so the mixed problem \eqref{mmu} has a least solution between $\alpha$ and $\beta$, which we denote by $x_\mu$. If $\mu=\alpha(b)$, then $x_\mu(b)=\alpha(b)$ and $x_\mu\ge\alpha$, so $x_\mu'(b)\le\alpha'(b)$; analogously, if $\mu=\beta(b)$, then $x_\mu'(b)\ge\beta'(b)$. Therefore, \eqref{condPQ} yields
    \begin{equation}\label{qmu}
        \begin{split}
            q(x_\mu(b),x_\mu'(b))\leq q(\alpha(b),\alpha'(b))\leq 0, \quad \text{if}\,\, \mu=\alpha(b), \\
            q(x_\mu(b),x'_\mu(b))\geq q(\beta(b),\beta'(b))\geq 0, \quad \text{if}\,\, \mu=\beta(b).
        \end{split}
    \end{equation}
    Hence, the set
    $$
    \Lambda=\{\mu\in[\alpha(b),\beta(b)]\,:\,q(x_\mu(b),x'_\mu(b))\geq0\}
    $$
    contains $\beta(b)$, and $\mu_*=\inf  \Lambda\in[\alpha(b),\beta(b)]$ is well defined. We will prove that $x_{\mu_*}$, the least solution of $(M_{\mu_*})$ between $\alpha$ and $\beta$, is the least solution of \eqref{eqpp2} between $\alpha$ and $\beta$.

    \noindent
    First, let $(\mu_n)_{n\in\mathbb N}\subset  \Lambda$ be such that $\mu_n\to\mu_*$. By Lemma \ref{lema:cdrob}, passing to a subsequence if necessary, $x_{\mu_n}\to x_0$ in ${\cal C}^1(I)$, where $x_0\in[\alpha,\beta]$ satisfies the differential inclusion, $x_0(b)=\lim_{n\to\infty}\mu_n=\mu_*$ and, by the continuity of $p$ and $q$,
    $$
    p(x_0(a),x_0'(a))=\lim_{n\to\infty}p(x_{\mu_n}(a),x_{\mu_n}'(a))=0, \qquad q(x_0(b),x_0'(b))=\lim_{n\to\infty}q(x_{\mu_n}(b),x_{\mu_n}'(b))\ge0.
    $$
    Thus, $x_0$ is a solution of $(M_{\mu_*})$ and, since $x_{\mu_*}$ is the least one, $x_{\mu_*}\le x_0$ in $I$. As $x_{\mu_*}(b)=x_0(b)=\mu_*$, we get $x_{\mu_*}'(b)\ge x_0'(b)$ and hence
    $$
    q(x_{\mu_*}(b),x_{\mu_*}'(b))\ge q(x_0(b),x_0'(b))\ge0.
    $$
    To see that $q(x_{\mu_*}(b),x_{\mu_*}'(b))=0$ we proceed by contradiction, assuming
    \begin{equation}\label{contq}
        q(x_{\mu_*}(b),x_{\mu_*}'(b))>0.
    \end{equation}
    If \eqref{contq} holds, the first inequality in \eqref{qmu} implies that $\mu_*>\alpha(b)$. Take a sequence $(\mu_n)_{n \in \mathbb N}\subset(\alpha(b),\mu_*)$ such that $\mu_n \to \mu_*$. For each $n\in\mathbb{N}$, we have $\mu_n\notin  \Lambda$, so $q(x_{\mu_n}(b),x'_{\mu_n}(b))<0$. Moreover, since $p(x_{\mu_*}(a),x_{\mu_*}'(a))=0$ and $x_{\mu_*}(b)=\mu_*>\mu_n$, the functions $\alpha$ and $x_{\mu_*}$ satisfy the assumptions of Lemma \ref{lema:mixed} with $\mu=\mu_n$ (recall Remark \ref{rem:nagu}), so $(M_{\mu_n})$ has a solution in $[\alpha,x_{\mu_*}]$ and, consequently, $x_{\mu_n}\le x_{\mu_*}$ in $I$. Reasoning as in the previous paragraph, passing to a subsequence, $x_{\mu_n}\to\widetilde x$ in ${\cal C}^1(I)$, where $\widetilde x\in[\alpha,x_{\mu_*}]$ is a solution of $(M_{\mu_*})$ such that $q(\widetilde x(b),\widetilde x'(b))\le0$. Since $x_{\mu_*}$ is the least solution of $(M_{\mu_*})$ between $\alpha$ and $\beta$, we have $\widetilde x=x_{\mu_*}$, and therefore $q(x_{\mu_*}(b),x_{\mu_*}'(b))\le0$, a contradiction with \eqref{contq}. Hence, we must have $q(x_{\mu_*}(b),x_{\mu_*}'(b))=0 $ and thus $x_{\mu_*}$ is a solution of \eqref{eqpp2}.

    We will now prove that $x_{\mu_*}$ is the least solution of \eqref{eqpp2} between $\alpha$ and $\beta$. Indeed, if $x\in[\alpha,\beta]$ is a solution of \eqref{eqpp2}, then it is also a solution of $(M_{x(b)})$, with $x(b)\in[\alpha(b),\beta(b)]$. Hence, $x_{x(b)}\leq x$ and, since $x_{x(b)}(b)=x(b)$, we have $x'_{x(b)}(b)\geq x'(b)$ and
    $$q(x_{x(b)}(b),x'_{x(b)}(b))\geq q(x(b),x'(b))=0,$$
    so $x(b)\in \Lambda$ and thus $\mu_*\leq x(b)$. Now, since $p(x(a),x'(a))=0$, the functions $\alpha$ and $x$ satisfy the assumptions of Lemma \ref{lema:mixed} with $\mu=\mu_*$, so $(M_{\mu_*})$ has a solution $z\in[\alpha,x]$, and therefore $x_{\mu_*}\le z\le x$ in $I$.
\end{proof}
\end{theorem}

\begin{remark}
Robin boundary conditions ${\cal B}_a(x)=v_a$, ${\cal B}_b(x)=v_b$, with $c_a,c_b,d_a,d_b\ge0$, correspond to the choices $p(x,y)=c_ax-d_ay-v_a$ and $q(x,y)=c_bx+d_by-v_b$, which satisfy \eqref{condPQ}, and in that case Definition \ref{def:alfainc2} reduces to the usual definition of lower and upper solutions. Therefore, Theorem \ref{teo:inc2} extends \cite[Theorem 1]{pp} and also the Neumann case, which was studied separately in \cite[Theorem 3.1]{ropa2}. Similarly, Theorem \ref{teo:inc1} with $h(x)=x$ and $k(x,y,z,w)=z-w$ includes the periodic boundary conditions.
\end{remark}

\section{Application to discontinuous ODEs}\label{sec:main}
In this section, we will use Theorems \ref{teo:inc1} and \ref{teo:inc2} to prove the existence of extremal Carathéodory--Filippov solutions for the original problems \eqref{P1} and \eqref{P2}, respectively.

Our proof of the existence of extremal solutions for problem \eqref{P1} relies on the existence of a well-ordered pair of lower and upper solutions for the same. Hence, we introduce below the notions of lower and upper solutions for the problem \eqref{P1}, following the definition given in \cite{ropa2} for the problem with Robin boundary conditions.
\begin{definition}
	\label{defalf}
	A function $\alpha\in W^{2,1}(I)$ is a lower solution of problem \eqref{P1} if 
	\begin{equation}
		k(\alpha(a),\alpha(b),\alpha'(a),\alpha'(b))\geq 0,\quad \alpha(b)=h(\alpha(a)),
	\end{equation}
	\begin{equation}\label{alphanlp}
		-\alpha''(t)\leq f(t,\alpha(t),\alpha'(t)) \quad \text{for a.a. } t\in I,
	\end{equation}
	and for a.a. $t\in I$ such that $(\alpha(t),\alpha'(t)) \in N(t)$ we have
	\begin{equation}\label{condalpha}
		f_*(t,\alpha(t),\alpha'(t)) \leq f(t,\alpha(t),\alpha'(t)) \leq f^*(t,\alpha(t),\alpha'(t)),
	\end{equation}
    where $f_*$ and $f^*$ are as in \eqref{fest}.
    
	Analogously, a function $\beta\in W^{2,1}(I)$ is an upper solution of problem \eqref{P1} if 
	\begin{equation}
		k(\beta(a),\beta(b),\beta'(a),\beta'(b))\leq 0,\quad \beta(b)=h(\beta(a)),
	\end{equation}
	\begin{equation}\label{betanlp}
		-\beta''(t)\geq f(t,\beta(t),\beta'(t)) \quad \text{for a.a. } t\in I,
	\end{equation}
	and for a.a. $t\in I$ such that $(\beta(t),\beta'(t)) \in N(t)$ we have
	\begin{equation}\label{condbeta}
		f_*(t,\beta(t),\beta'(t)) \leq f(t,\beta(t),\beta'(t)) \leq f^*(t,\beta(t),\beta'(t)).
	\end{equation}
\end{definition}

Following the same steps, we next introduce the definition of lower and upper solutions for problem \eqref{P2}.

\begin{definition}
	\label{defalf2}
	A function $\alpha\in W^{2,1}(I)$ is a lower solution of problem \eqref{P2} if 
	\begin{equation}
		p(\alpha(a),\alpha'(a))\leq 0,\quad q(\alpha(b),\alpha'(b))\leq 0,
	\end{equation}
	\eqref{alphanlp} holds, and for a.a. $t\in I$ such that $(\alpha(t),\alpha'(t)) \in N(t)$ condition \eqref{condalpha} holds.
    
	Analogously, a function $\beta\in W^{2,1}(I)$ is an upper solution of problem \eqref{P2} if 
	\begin{equation}
		p(\beta(a),\beta'(a))\geq 0,\quad q(\beta(b),\beta'(b))\geq 0,
	\end{equation}
	\eqref{betanlp} holds, and for a.a. $t\in I$ such that $(\beta(t),\beta'(t)) \in N(t)$ condition \eqref{condbeta} holds.
\end{definition}

It is important to note that conditions \eqref{condalpha} and \eqref{condbeta} become superfluous if $f(t,\cdot,\cdot)$ is continuous for a.a. $t \in I$. In particular, Definitions \ref{defalf} and \ref{defalf2} reduce to the classical definition of lower and upper solutions if $f$ is a Carath\'eodory function.

However, these conditions cannot be dropped. On the one hand, they are needed to prove that lower (upper) solutions of \eqref{P1} and \eqref{P2} are lower (upper) solutions of \eqref{inc1} and \eqref{inc2}, respectively, with $F$ as in \eqref{fili}, as the following proposition states. On the other hand, without them the existence results in Theorems \ref{teo:P1} and \ref{teo:P2} below may fail, even if all the remaining assumptions are satisfied (see Example \ref{ex:nec}). The proof of the next proposition is omitted, as it is identical to the one in \cite[Proposition 4.4]{ropa2}, since it does not involve the boundary conditions.

\begin{proposition}
	\label{proalpha}
	Let $i\in\{1,2\}$ and let $\alpha,\beta\in W^{2,1}(I)$ be lower and upper solutions of problem $(P_i)$. Then, $\alpha$ and $\beta$ are lower and upper solutions for problem $(I_i)$.
\end{proposition}

The next step is to reformulate the Nagumo conditions $(H_1')$ and $(H_2')$ in terms of a single-valued function. We include below the reformulation of the two conditions in a compact way, for $i\in\{1,2\}$:
\begin{itemize}
	\item[$(H_i)$] There exist a lower solution $\alpha$ and an upper solution $\beta$ of problem $(P_i)$ such that $\alpha\leq\beta$ on $I$ and the following Nagumo condition holds: there exist $\varepsilon>0$ and a function $\theta\in C([0,\infty),(0,\infty))$ such that $|f(t,x,y)|\leq \theta(|y|)$ for a.a. $t\in I$ and $x,y\in\mathbb R$ with $\alpha(t)-\varepsilon\leq x \leq \beta(t)+\varepsilon$, and for some $M>0$ we have
	\begin{equation}
    \label{nagu}
		\int_{r}^M\dfrac{s}{\theta(s)}\,\,\mathrm{d}s>\max_{t\in I}\beta(t)-\min_{t\in I}\alpha(t),
	\end{equation}
	
	\noindent
	where $r=\max\left\{|\alpha(b)-\beta(a)|,|\beta(b)-\alpha(a)|\right\}/(b-a)$.
\end{itemize}

\begin{remark}\label{obs:nagu1}
One can easily check that if $|f(t,x,y)|\leq \theta(|y|)$ for a.a. $t\in I$ and $x,y\in\mathbb R$ with $\alpha(t)-\varepsilon\leq x \leq \beta(t)+\varepsilon$, then $||F(t,x,y)||\leq \theta(|y|)$ for a.a. $t\in I$ and $\alpha(t)\leq x \leq \beta(t)$, for $F$ defined as in \eqref{fili}. This, together with Proposition \ref{proalpha}, implies that if $(H_i)$ holds, then so does $(H_i')$ for $F$ as in \eqref{fili} and $i\in\{1,2\}$.  
\end{remark}

The last ingredient is a condition on the discontinuity sets $N(t)$ which guarantees that Filippov solutions are, in fact, Carath\'eodory solutions. Given $\alpha,\beta\in{\cal C}(I)$ such that $\alpha\le\beta$ on $I$, and $M>0$, we say that condition $(H_\tau)$ holds if there exist ${\cal C} \subset \mathbb N$, null measure sets $A_k \subset \mathbb R$, $k \in {\cal C}$, and differentiable mappings $\tau_k:[a_k,b_k] \times \mathbb R^2 \longrightarrow \mathbb R$, $[a_k,b_k] \subset I$, such that for a.a. $t \in I$ the following condition holds:
    \begin{enumerate}
        \item [$(H_\tau)$] For each $(x,y) \in N(t)$ such that $x\in[\alpha(t),\beta(t)]$ and $y\in[-M,M]$ there exists $k \in {\cal C}$ such that $t \in [a_k,b_k]$, $\tau_k(t,x,y) \in A_k$, and the following transversality condition holds:
	\begin{equation}
		\label{trans}
		\nabla \tau_k(t,x,y) \cdot (1,y,z) \neq 0 \quad \mbox{for all} \, \, -z \in  \left[
		f_*(t,x,y),f^*(t,x,y)
		\right].
	\end{equation}
    \end{enumerate}

The following lemma \cite[Lemma 5.8.13]{bo} is crucial in the proof of the next result.
\begin{lemma}
	\label{lnull}
	Let $a, \, b \in \mathbb R$, $a<b$. If $\varphi:[a,b] \longrightarrow \mathbb R$ is almost everywhere differentiable on $[a,b]$, then for each null measure set $A \subset \mathbb R$ there exists a null measure set $B \subset \varphi^{-1}(A)$ such that
	$$\varphi'(t)=0 \quad \mbox{for all $t \in \varphi^{-1}(A) \setminus B$.}$$
\end{lemma}

The next lemma is essentially contained in the proof of \cite[Theorem 4.6]{ropa2}. We include its proof for completeness, since it does not depend on the boundary conditions.

\begin{lemma}\label{lema:FC}
Let $f: I \times \mathbb R^2 \longrightarrow \mathbb R$ satisfy conditions $(i)$, $(ii)$ and $(iii)$, and let $F$ be defined as in \eqref{fili}. Let $\alpha,\beta\in{\cal C}(I)$, $\alpha\le\beta$ on $I$, and $M>0$ be such that condition $(H_\tau)$ holds. If $x\in W^{2,1}(I)$ is such that $\alpha\le x\le\beta$ and $|x'|\le M$ on $I$, and
$$-x''(t)\in F(t,x(t),x'(t))\quad\text{for a.a. $t\in I$,}$$
then $-x''(t)=f(t,x(t),x'(t))$ for a.a. $t\in I$.
\begin{proof}
Let $E\subset I$ be a null measure set such that for every $t\in I\setminus E$ conditions $(i)$ and $(H_\tau)$ hold, $x'$ is differentiable at $t$, and
$$
-x''(t)\in\left[f_*(t,x(t),x'(t)),f^*(t,x(t),x'(t))\right]
$$
(see Lemma \ref{lema1}). Condition $(i)$ guarantees that for every $t\in I\setminus E$ such that $(x(t),x'(t))\notin N(t)$, the restriction of $f(t,\cdot,\cdot)$ to $\mathbb R^2\setminus N(t)$ is continuous at $(x(t),x'(t))$, and therefore the definitions of $f_*$ and $f^*$ in \eqref{fest} ensure that
$$
-x''(t)\in\left[f_*(t,x(t),x'(t)),f^*(t,x(t),x'(t))\right]=\left\{f(t,x(t),x'(t)) \right\},
$$
hence $-x''(t)=f(t,x(t),x'(t))$. As a result, it suffices to show that $J=\left\{t\in I\setminus E:(x(t),x'(t))\in N(t)\right\}$ is a null measure set. Since $x(t)\in[\alpha(t),\beta(t)]$ and $|x'(t)|\le M$ for all $t\in I$, condition $(H_\tau)$ implies that $J=\bigcup_{k\in{\cal C}}J_k$, where $J_k$ is the set of those $t\in J\cap[a_k,b_k]$ such that $\tau_k(t,x(t),x'(t))\in A_k$ and \eqref{trans} holds for $k$ at the point $(t,x(t),x'(t))$. Since ${\cal C}$ is countable, the proof is reduced to showing that each $J_k$ is null. Fix $k\in{\cal C}$ and define 
$$\varphi:t\in[a_k,b_k]\longmapsto\varphi(t)=\tau_{k}(t,x(t),x'(t)),$$ 
which is differentiable at every $t\in[a_k,b_k]\setminus E$. Since $J_k\subset\varphi^{-1}(A_k)$ and $A_k$ is null, Lemma \ref{lnull} provides a null measure set $B\subset\varphi^{-1}(A_k)$ such that $\varphi'(t)=0$ for every $t\in \varphi^{-1}(A_k)\setminus B$. If there were some $t\in J_k\setminus B$, then $t\notin E$ and the chain rule would yield
$$\nabla\tau_{k}(t,x(t),x'(t))\cdot(1,x'(t),x''(t))=\varphi'(t)=0,$$
a contradiction with \eqref{trans} for $z=x''(t)$, since $-x''(t) \in [f_*(t,x(t),x'(t)),f^*(t,x(t),x'(t))]$. Therefore, $J_k\subset B$ is a null measure set.
\end{proof}
\end{lemma}

Finally we get to the following existence result for problem \eqref{P1}.

\begin{theorem}\label{teo:P1}
    Let $f: I \times \mathbb R^2 \longrightarrow \mathbb R$ satisfy conditions $(i)$, $(ii)$, $(iii)$, let $h:\mathbb{R}\rightarrow\mathbb{R}$ be continuous and nondecreasing, and let $k:\mathbb{R}^4\rightarrow\mathbb{R}$ be continuous and satisfy \eqref{condK}. Assume that condition $(H_1)$ holds and that condition $(H_\tau)$ holds for $\alpha$, $\beta$ and $M$ given by $(H_1)$.
	
	Then, problem \eqref{P1} has the extremal Carath\'eodory--Filippov solutions between $\alpha$ and $\beta$. Moreover, any Carath\'eodory--Filippov solution $x \in [\alpha,\beta]$ satisfies $|x'(t)| \le M$ for all $t \in I$.
    \begin{proof}
        By Proposition \ref{proF}, Proposition \ref{proalpha} and Remark \ref{obs:nagu1}, Theorem \ref{teo:inc1} applies to problem \eqref{inc1}. Hence, \eqref{inc1} has the extremal solutions $x_*$ and $x^*$ between $\alpha$ and $\beta$ which, by definition, are the least and the greatest Filippov solutions of \eqref{P1} between $\alpha$ and $\beta$. Moreover, every solution $x\in[\alpha,\beta]$ of \eqref{inc1} satisfies $|x'|\le M$ on $I$, so Lemma \ref{lema:FC} implies that it is also a Carath\'eodory solution of \eqref{P1}. In particular, $x_*$ and $x^*$ are Carath\'eodory--Filippov solutions of \eqref{P1} and, since every Carath\'eodory--Filippov solution of \eqref{P1} between $\alpha$ and $\beta$ is a solution of \eqref{inc1}, they are the extremal ones.
    \end{proof}
\end{theorem}

The same arguments, now based on Theorem \ref{teo:inc2}, lead to the existence of extremal solutions for problem \eqref{P2}. 
\begin{theorem}\label{teo:P2}
    Let $f: I \times \mathbb R^2 \longrightarrow \mathbb R$ satisfy conditions $(i)$, $(ii)$, $(iii)$, and let $p,q:\mathbb{R}^2\rightarrow\mathbb{R}$ be continuous functions satisfying \eqref{condPQ}. Assume that condition $(H_2)$ holds and that condition $(H_\tau)$ holds for $\alpha$, $\beta$ and $M$ given by $(H_2)$.
	
	Then, problem \eqref{P2} has the extremal Carath\'eodory--Filippov solutions between $\alpha$ and $\beta$. Moreover, any Carath\'eodory--Filippov solution $x \in [\alpha,\beta]$ satisfies $|x'(t)| \le M$ for all $t \in I$.
\begin{proof}
    It suffices to repeat the proof of Theorem \ref{teo:P1}, using Theorem \ref{teo:inc2} instead of Theorem \ref{teo:inc1}.
\end{proof}
\end{theorem}

\begin{remark}
    A sharper a priori bound on $x'$ in Theorems \ref{teo:P1} and \ref{teo:P2} allows one to relax condition \eqref{trans}. More precisely, if there exists $M'\in(0,M)$ such that every solution $x \in [\alpha, \beta]$ of \eqref{inc1} (respectively, \eqref{inc2}), i.e., every Filippov solution between $\alpha$ and $\beta$, satisfies $|x'(t)| \leq M'$ in $I$, then condition \eqref{trans} only needs to be verified for $y \in [-M', M']$.
\end{remark}

\begin{example}\label{ex:nec}
The following example shows that condition \eqref{condalpha} cannot be removed from Definition \ref{defalf} in Theorem \ref{teo:P1}. Let $a>0$ and consider the periodic problem
\begin{equation}\label{exnec}
-x''(t)=f(x(t),x'(t)) \quad \text{for a.a. } t\in I=[0,1], \qquad x(1)=x(0), \quad x'(0)=x'(1),
\end{equation}
where
$$
f(x,y)=\left\{
\begin{array}{rl}
-a, & \text{if } (x,y)\neq(0,0),\\
a, & \text{if } (x,y)=(0,0),
\end{array}
\right.
$$
which is problem \eqref{P1} with $h(x)=x$ and $k(x,y,z,w)=z-w$. One can easily check that $(i)$, $(ii)$ and $(iii)$ hold with $N(t)=\{(0,0)\}$ for all $t\in I$, and $f_*(x,y)=f^*(x,y)=-a$ for all $(x,y)\in\mathbb R^2$.

The constant function $\alpha\equiv0$ satisfies the boundary conditions and $-\alpha''(t)=0<a=f(\alpha(t),\alpha'(t))$ for all $t\in I$, so it satisfies all the requirements in Definition \ref{defalf} except \eqref{condalpha}, which fails because $(\alpha(t),\alpha'(t))=(0,0)\in N(t)$ and $f(0,0)=a>-a=f^*(0,0)$. On the other hand, the constant function $\beta\equiv1$ is an upper solution of \eqref{exnec}, since $-\beta''=0\ge-a=f(\beta(t),\beta'(t))$ and $(\beta(t),\beta'(t))=(1,0)\notin N(t)$. 

\noindent
Moreover, the Nagumo condition in $(H_1)$ holds with $\theta\equiv a$ and any $M>\sqrt{1+2a}$, and condition $(H_\tau)$ holds with ${\cal C}=\{1\}$, $[a_1,b_1]=I$, $\tau_1(t,x,y)=y$ and $A_1=\{0\}$, because $$\nabla\tau_1(t,0,0)\cdot(1,0,z)=z=a\neq0,\quad\text{for $-z\in[f_*(0,0),f^*(0,0)]=\{-a\}$.}$$

However, problem \eqref{exnec} has no Carath\'eodory solutions. Assume, on the contrary, that $x$ is a Carath\'eodory solution of \eqref{exnec} and let $Z=\{t\in I\,:\,(x(t),x'(t))=(0,0)\}$. On the one hand, applying Lemma \ref{lnull} with $\varphi=x'$ and $A=\{0\}$, we deduce that $x''(t)=0$ for a.a. $t\in Z$. On the other hand, we have that $x''(t)=-f(0,0)=-a$ for a.a. $t\in Z$, so $Z$ must have null measure. Therefore, 
$$x''(t)=-f(x(t),x'(t))=a\quad \text{for a.a. $t\in I$},$$
and 
$$x'(1)-x'(0)=\int_0^1x''(s)ds=a\neq0,$$
a contradiction with the boundary conditions. Since $F(t,x,y)=\{-a\}$ for all $(x,y)\in\mathbb R^2$, the same argument shows that \eqref{exnec} has no Filippov solutions either. Notice that $\alpha$ is not a lower solution of \eqref{inc1}, because $-F(t,0,0)\cap(-\infty,\alpha''(t)]=\{a\}\cap(-\infty,0]=\emptyset$, so Proposition \ref{proalpha} fails without condition \eqref{condalpha}.

\noindent
The same function $f$ shows that condition \eqref{condalpha} cannot be removed from Definition \ref{defalf2} in Theorem \ref{teo:P2} either. Indeed, consider the Neumann conditions $x'(0)=x'(1)=0$, which correspond to problem \eqref{P2} with $p(x,y)=-y$ and $q(x,y)=y$. The functions $\alpha\equiv0$ and $\beta\equiv1$ satisfy the boundary requirements in Definition \ref{defalf2}, and the remaining computations above are still valid. However, the previous argument shows that $x'(1)-x'(0)=a\neq0$ for any Carath\'eodory or Filippov solution $x$, so this Neumann problem has no Carath\'eodory or Filippov solutions.
\end{example}

\subsection{An example: a damped inverted pendulum equation with discontinuous coefficients}\label{sec:exnl}
Let $\delta>0$ and $\mu>1/4$ be fixed, and consider the problem
\begin{equation}\label{exnl}
\left\{
\begin{array}{ll}
-x''(t) = f(t,x(t),x'(t)) \quad \text{for a.a. } t \in I=[0,1],\\
x'(0)=(x'(1))^3,\\
x(1) = \arctan(x(0)),
\end{array}
\right.
\end{equation}
where $f:I\times\mathbb R^2\to\mathbb R$ is given by
$$
f(t,x,y)=-e(t)-2x+c(t,x,y)\,y,
$$
with
$$
e(t)=\left\{
\begin{array}{ll}
\mathrm{sgn}\left(\sin(\pi/t)\right), & t\in(0,1],\\
0, & t=0,
\end{array}
\right.
\quad\text{and}\quad
c(t,x,y)=1+\left\{\frac{1}{\delta}\left(\frac{y^2}{2}-x^2-\mu t\right)\right\},
$$
where $\lfloor\cdot\rfloor$ is the floor function and $\{s\}=s-\lfloor s\rfloor$ denotes the fractional part of $s\in\mathbb R$. Problem \eqref{exnl} corresponds to problem \eqref{P1} for $a=0$, $b=1$, $h(x)=\arctan(x)$ and $k(x,y,z,w)=z-w^3$, which satisfy \eqref{condK}. 

Writing the differential equation as
$$
x''(t)+c(t,x(t),x'(t))\,x'(t)-2x(t)=e(t),
$$
problem \eqref{exnl} could be regarded as a model for a damped inverted pendulum near its upright equilibrium position, driven by an external force. Indeed, if $x$ denotes the angle with respect to the vertical, the term $2x$ represents the linearization of the gravitational force, $c$ is the damping coefficient and $e(t)$ is the external force, which changes its sign infinitely many times near $t=0$. In our case, the damping coefficient depends on the mechanical energy of the pendulum,
$$
E(x,x')=\frac{(x')^2}{2}-x^2,
$$
and it has a jump discontinuity each time $E$ crosses one of the thresholds $\mu t+\delta n$, $n\in\mathbb Z$.

\noindent
Therefore, the function $f$ is discontinuous with respect to all its variables. On the one hand, $e$ presents discontinuities at the points $t=1/n$, $n\in\mathbb N$, which accumulate at $t=0$. On the other hand, for each $t\in I$, the function $f(t,\cdot,\cdot)$ is discontinuous on the family of hyperbolas $y^2/2-x^2=\mu t+\delta n$, $n\in\mathbb Z$, which can be made as close to each other as we wish by taking $\delta$ small.

\medbreak
Let us check conditions $(i)$, $(ii)$, and $(iii)$ introduced at the beginning of Section \ref{sec:fili}. Observe that, for every $(t,x,y) \in I \times \mathbb R^2$, we have
\begin{equation}
	\label{efnl}
f(t,x,y)=-e(t)-2x+\left(1-n+\frac{1}{\delta}\left(\frac{y^2}{2}-x^2-\mu t\right)\right)y
\end{equation}
if $\mu t+\delta n \le y^2/2-x^2 <\mu t+\delta (n+1)$, $n \in \mathbb Z$, so, for each $t \in I$, the mapping $(x,y) \longmapsto f(t,x,y)$ is continuous on $\mathbb R^2 \setminus N(t)$, where
\begin{equation}
\label{ndisnl}
N(t)=\bigcup_{n \in \mathbb Z}\left\{(x,y)\in\mathbb R^2 \, : \, \frac{y^2}{2}-x^2=\mu t+\delta n \right\}.
\end{equation}
Note that each set $N(t)$ has null measure in $\mathbb R^2$, since it is the countable union of one-dimensional curves. Thus, condition $(i)$ is satisfied.

\noindent
In order to check condition $(ii)$, we start by observing that, for each fixed $(x_0,y_0) \in \mathbb R^2$, the mapping
$$t \in I \longmapsto f(t,x_0,y_0)=-e(t)-2x_0+\left(1+\left\{\frac{1}{\delta}\left(\frac{y_0^2}{2}-x_0^2-\mu t\right)\right\}\right)y_0$$
is measurable, because $e$ is constant on each interval $(1/(n+1),1/n)$, $n\in\mathbb N$, and the last summand is piecewise affine. Moreover, by \eqref{ndisnl}, we have $(x_0,y_0)\in N(t)$ if and only if $\mu t=y_0^2/2-x_0^2-\delta n$ for some $n\in\mathbb Z$. Since $\mu\neq0$, this holds for an at most finite number of $t$'s in $I=[0,1]$. Therefore, the set $\{t\in I\,:\,(x_0,y_0)\in N(t)\}$ is finite, and condition $(ii)$ follows from Remark \ref{rem:ii}(a).

\noindent
Lastly, since $|e(t)|\leq 1$ and $|c(t,x,y)|\leq 2$ for every $t\in I$, condition $(iii)$ is satisfied taking $\psi_r(t)=1+4r$ for each $r>0$.

We now move onto checking the Nagumo condition $(H_1)$. Observe that the functions $\alpha,\beta :I\to\mathbb{R}$ given by
$$
\alpha(t)=-1+\left(1-\frac\pi4\right)t \quad\text{and}\quad\beta(t)=1-\left(1-\frac\pi4\right)t =-\alpha(t),
$$
are, respectively, a lower and an upper solution for problem \eqref{exnl}. Indeed, $\alpha(1)=-\pi/4=\arctan(\alpha(0))$ and $\alpha'(0)-(\alpha'(1))^3=(1-\pi/4)-(1-\pi/4)^3>0$. Moreover, since $\alpha(t)\le-\pi/4$, $c\ge1$ and $e\le1$, we have
$$f(t,\alpha(t),\alpha'(t))\ge-1+\frac{\pi}{2}+\left(1-\frac\pi4\right)=\frac{\pi}{4}>0=-\alpha''(t)\quad\text{for all $t\in I$.}$$
Analogously, $\beta(1)=\pi/4=\arctan(\beta(0))$, $\beta'(0)-(\beta'(1))^3=-\left(1-\frac\pi4\right)+\left(1-\frac\pi4\right)^3<0$ and
$$f(t,\beta(t),\beta'(t))\le1-\frac{\pi}{2}-\left(1-\frac\pi4\right)=-\frac{\pi}{4}<0=-\beta''(t)\quad\text{for all $t\in I$.}$$
Observe that we do not have to worry about conditions \eqref{condalpha} and \eqref{condbeta}. Indeed, since $1-\pi/4\neq0$, the mapping
$$t\longmapsto\frac{\alpha'(t)^2}{2}-\alpha(t)^2-\mu t=-\left(1-\frac\pi4\right)^2t^2+\left(2-\frac\pi2-\mu\right)t+\frac{(1-\pi/4)^2}{2}-1$$
is a nonconstant polynomial, so it takes values in $\delta\mathbb Z$ only for finitely many $t\in I$. Hence, $(\alpha(t),\alpha'(t))\in N(t)$ only for finitely many $t\in I$, and the same holds for $\beta$, because $\beta'(t)^2/2-\beta(t)^2-\mu t$ is the same polynomial.

\noindent
Clearly, $\alpha \le \beta$ on $I$, and $-1\le\alpha(t) \le \beta(t) \le 1$ for all $t \in I$. For the Nagumo condition, take $\varepsilon=1/4$ in $(H_1)$ and notice that $|x| \le 5/4$ whenever $\alpha(t)-\varepsilon\leq x \leq \beta(t)+\varepsilon$. Thus, defining $\theta(s)=7/2+2s$ for all $s \in [0,\infty)$, we have that
$$|f(t,x,y)| \le \theta(|y|) \quad \text{for all $t\in I$ and $(x,y)\in\mathbb R^2$ with $|x|\le 5/4$.}$$
Now, since $r=1+\pi/4$ and $\max_{t\in I}\beta(t)-\min_{t\in I}\alpha(t)=2$, condition \eqref{nagu} reduces to
$$\int_{1+\pi/4}^M\dfrac{s}{7/2+2s}\,ds>2 \Leftrightarrow M>7.4611...$$
so, for instance, $M=7.5$ is a valid Nagumo constant.

In order to apply Theorem \ref{teo:P1} it only remains to check the transversality condition $(H_\tau)$ holds. To this end, take ${\cal C}=\{1\}$, $[a_1,b_1]=I$, $A_1=\delta \mathbb Z$ and define
$$\tau_1(t,x,y)=\frac{y^2}{2}-x^2-\mu t \quad\text{for all $(t,x,y) \in I \times \mathbb R^2$.}$$
From \eqref{ndisnl}, it follows directly that for each $t \in I$ and $(x,y)\in N(t)$, there is some $\delta n \in A_1$ such that $\tau_1(t,x,y)=\delta n$. Moreover, $\nabla\tau_1(t,x,y)=(-\mu,-2x,y)$,
so condition \eqref{trans} in this case means that for any $(x,y) \in N(t)$ we must have
\begin{equation}
\label{transnl}
-\mu-2xy+yz \neq 0 \quad \mbox{for all} \, \, -z \in  \left[f_*(t,x,y),f^*(t,x,y)\right].
\end{equation}
Since $c$ takes values in $[1,2]$, \eqref{efnl} implies that any $-z\in[f_*(t,x,y),f^*(t,x,y)]$ can be written as $-z=-e(t)-2x+\lambda y$ for some $\lambda\in[1,2]$. Hence, since $|e(t)|\le1$,
$$-\mu-2xy+yz=-\left(\lambda y^2-e(t)\,y+\mu\right)\le-\left(y^2-|y|+\mu\right)=-\left(\left(|y|-\frac12\right)^2+\mu-\frac14\right)<0,$$
and \eqref{transnl} holds because $\mu>1/4$.

From a physical point of view, the previous computation shows that $t\longmapsto E(x(t),x'(t))-\mu t$ is strictly decreasing along any Filippov solution $x$, so the solutions cross the discontinuity curves instead of sliding along them.

Summing up, we can apply Theorem \ref{teo:P1} to deduce the existence of the extremal Carath\'eodory--Filippov solutions between $\alpha$ and $\beta$ for problem \eqref{exnl}. Moreover, any Carathéodory–Filippov solution $x$ between $\alpha$ and $\beta$ satisfies $|x'(t)|\le7.5$ for all $t\in I$. 
\section{Functional differential equations and functional boundary conditions}\label{sec:fun}
Lastly, we generalize the existence results obtained in the previous sections to the case of functional differential equations with functional boundary conditions, using an iterative method by Heikkilä and Lakshmikantham \cite{hela}. Here, we will prove the existence of extremal solutions for the following two problems
\begin{equation}\tag{$\widetilde P_1$}\label{P1fun}
    \left\{
    \begin{array}{lll}
   -x''(t)=f(t,x(t),x'(t),x) \quad \text{for a.a. $t \in I=[a,b],$}\\ 
   k(x(a),x(b),x'(a),x'(b),x)=0, \\
   x(b)=h(x(a)),
   \end{array}
   \right.
\end{equation}
and
\begin{equation}\tag{$\widetilde P_2$}\label{P2fun}
    \left\{
    \begin{array}{lll}
  -x''(t)=f(t,x(t),x'(t),x) \quad \text{for a.a. $t \in I=[a,b],$}
   \\ p(x(a),x'(a),x)=0,\\
   q(x(b),x'(b),x)=0,
   \end{array}
   \right.
\end{equation}
where $h:\mathbb{R}\rightarrow\mathbb{R}$ is continuous and nondecreasing, as in \eqref{P1}, $f:I\times\mathbb R^2\times{\cal C}(I)\longrightarrow\mathbb R$ is not necessarily continuous, and the boundary functions $k:\mathbb R^4\times{\cal C}(I)\longrightarrow\mathbb R$ and $p,q:\mathbb R^2\times{\cal C}(I)\longrightarrow\mathbb R$ may also depend on the whole function $x$. Since the last argument of $f$ is the whole function $x$, and not only its value at $t$, the differential equation in \eqref{P1fun} and \eqref{P2fun} includes, for instance, integro-differential equations, equations with delays or deviated arguments and so on. Similarly, the functional dependence in the boundary conditions allows us to consider, among others, multipoint and integral boundary conditions (see Remark \ref{rem:monfun} below). Functional boundary conditions of these types have been studied by means of lower and upper solutions in \cite{cp00,fpr}, where they have the same form as those in \eqref{P1fun}, in \cite{cop}, where they have the same form as those in \eqref{P2fun}, and in \cite{pr3}, for problems on the half-line; see also the survey \cite{cab}.

Before proceeding to the existence theorems for these problems, let us introduce some notations and definitions. For each $\gamma\in{\cal C}(I)$, we write
$$
f_\gamma(t,x,y)=f(t,x,y,\gamma),\quad k_\gamma(x,y,z,w)=k(x,y,z,w,\gamma),\quad p_\gamma(x,y)=p(x,y,\gamma),\quad q_\gamma(x,y)=q(x,y,\gamma),
$$
and we denote by $(P_1^\gamma)$ the problem \eqref{P1} with $f$ and $k$ replaced by $f_\gamma$ and $k_\gamma$, respectively, and by $(P_2^\gamma)$ the problem \eqref{P2} with $f$, $p$ and $q$ replaced by $f_\gamma$, $p_\gamma$ and $q_\gamma$, respectively. We say that $x\in W^{2,1}(I)$ is a Carath\'eodory--Filippov solution of $(\widetilde P_i)$ if it is a Carath\'eodory--Filippov solution of $(P_i^x)$, that is, of the problem obtained by fixing $\gamma=x$ in the last argument of $f$ and of the boundary functions. Moreover, given $\alpha,\beta\in AC(I)$ such that $\alpha\le\beta$ on $I$, we denote $[\alpha,\beta]=\{\gamma\in AC(I)\,:\,\alpha\le\gamma\le\beta \text{ on } I\}$.

Since the boundary conditions in \eqref{P1fun} and \eqref{P2fun} depend on the whole function, the notions of lower and upper solutions must specify which function is inserted in the last argument of the boundary functions. As usual in the literature on functional boundary conditions (see \cite[Definition 2.1]{fpr} and \cite[Definition 2.7]{pr3}), we insert the lower (respectively, upper) solution itself.

\begin{definition}\label{def:lufun}
We say that $\alpha\in W^{2,1}(I)$ is a lower solution of \eqref{P1fun} if
$$
k(\alpha(a),\alpha(b),\alpha'(a),\alpha'(b),\alpha)\ge 0,\qquad \alpha(b)=h(\alpha(a)),
$$
and
\begin{equation}\label{alphafun}
-\alpha''(t)\le f(t,\alpha(t),\alpha'(t),\alpha)\quad\text{for a.a. $t\in I$.}
\end{equation}
Similarly, we say that $\beta\in W^{2,1}(I)$ is an upper solution of \eqref{P1fun} if
$$
k(\beta(a),\beta(b),\beta'(a),\beta'(b),\beta)\le 0,\qquad \beta(b)=h(\beta(a)),
$$
and
\begin{equation}\label{betafun}
-\beta''(t)\ge f(t,\beta(t),\beta'(t),\beta)\quad\text{for a.a. $t\in I$.}
\end{equation}
Analogously, $\alpha\in W^{2,1}(I)$ is a lower solution of \eqref{P2fun} if \eqref{alphafun} holds and
$$
p(\alpha(a),\alpha'(a),\alpha)\le 0,\qquad q(\alpha(b),\alpha'(b),\alpha)\le 0,
$$
and $\beta\in W^{2,1}(I)$ is an upper solution of \eqref{P2fun} if \eqref{betafun} holds and
$$
p(\beta(a),\beta'(a),\beta)\ge 0,\qquad q(\beta(b),\beta'(b),\beta)\ge 0.
$$
\end{definition}

In other words, a lower (respectively, upper) solution of $(\widetilde P_i)$ satisfies the boundary requirements and the differential inequality of a lower (respectively, upper) solution of $(P_i^\gamma)$ for the particular choice $\gamma=\alpha$ (respectively, $\gamma=\beta$). Conditions \eqref{condalpha} and \eqref{condbeta} are not included in Definition \ref{def:lufun}, since they will follow from condition (b) in Theorem \ref{teo:fun1} below. The next lemma shows that suitable monotonicity conditions on $f$, $k$, $p$ and $q$ with respect to their last variable guarantee that $\alpha$ and $\beta$ satisfy the same requirements for every $\gamma\in[\alpha,\beta]$.

\begin{lemma}\label{lem:lufun}
Let $i\in\{1,2\}$ and let $\alpha,\beta\in W^{2,1}(I)$ be, respectively, a lower and an upper solution of $(\widetilde P_i)$ such that $\alpha\le\beta$ on $I$. Assume that, for a.a. $t\in I$, all $x\in[\alpha(t),\beta(t)]$ and all $y\in\mathbb R$, the mapping $\gamma\in[\alpha,\beta]\longmapsto f(t,x,y,\gamma)$ is nondecreasing and, moreover,
\begin{itemize}
\item if $i=1$, the mapping $\gamma\in[\alpha,\beta]\longmapsto k(x,y,z,w,\gamma)$ is nondecreasing for all $(x,y,z,w)\in\mathbb R^4$;
\item if $i=2$, the mappings $\gamma\in[\alpha,\beta]\longmapsto p(x,y,\gamma)$ and $\gamma\in[\alpha,\beta]\longmapsto q(x,y,\gamma)$ are nonincreasing for all $(x,y)\in\mathbb R^2$.
\end{itemize}
Then, for every $\gamma\in[\alpha,\beta]$, the functions $\alpha$ and $\beta$ satisfy, respectively, \eqref{alphanlp} and \eqref{betanlp} with $f$ replaced by $f_\gamma$, as well as the boundary requirements of a lower and an upper solution of $(P_i^\gamma)$ in Definition \ref{defalf} (if $i=1$) or Definition \ref{defalf2} (if $i=2$).
\begin{proof}
Fix $\gamma\in[\alpha,\beta]$. Since $\alpha\le\gamma\le\beta$ on $I$, the monotonicity of $f$ with respect to its last variable yields
$$
-\alpha''(t)\le f(t,\alpha(t),\alpha'(t),\alpha)\le f_\gamma(t,\alpha(t),\alpha'(t))\quad\text{and}\quad -\beta''(t)\ge f(t,\beta(t),\beta'(t),\beta)\ge f_\gamma(t,\beta(t),\beta'(t))
$$
for a.a. $t\in I$. If $i=1$, the monotonicity of $k$ yields
$$
k_\gamma(\alpha(a),\alpha(b),\alpha'(a),\alpha'(b))\ge k(\alpha(a),\alpha(b),\alpha'(a),\alpha'(b),\alpha)\ge 0
$$
and
$$
k_\gamma(\beta(a),\beta(b),\beta'(a),\beta'(b))\le k(\beta(a),\beta(b),\beta'(a),\beta'(b),\beta)\le 0,
$$
while the conditions $\alpha(b)=h(\alpha(a))$ and $\beta(b)=h(\beta(a))$ do not depend on $\gamma$. If $i=2$, since $p$ and $q$ are nonincreasing in their last variable, we have
$$
p_\gamma(\alpha(a),\alpha'(a))\le p(\alpha(a),\alpha'(a),\alpha)\le 0,\qquad q_\gamma(\alpha(b),\alpha'(b))\le q(\alpha(b),\alpha'(b),\alpha)\le 0,
$$
and
$$
p_\gamma(\beta(a),\beta'(a))\ge p(\beta(a),\beta'(a),\beta)\ge 0,\qquad q_\gamma(\beta(b),\beta'(b))\ge q(\beta(b),\beta'(b),\beta)\ge 0.
$$
\end{proof}
\end{lemma}

\begin{remark}\label{rem:monfun}
Notice that, if $c_a,c_b,d_a,d_b,\lambda_1,\dots,\lambda_m\ge 0$, $\eta_1,\dots,\eta_m\in I$ and $g\in L^1(I)$ is nonnegative, then the functions
$$
p(x,y,\gamma)=c_ax-d_ay-\sum_{j=1}^m\lambda_j\,\gamma(\eta_j),\qquad q(x,y,\gamma)=c_bx+d_by-\int_a^b g(s)\,\gamma(s)\,ds,
$$
satisfy the assumptions on $p$ and $q$ in Theorem \ref{teo:fun2} below, and they lead to multipoint and integral boundary conditions of Sturm--Liouville type (cf. \cite{cop}). Finally, we point out that no continuity of $k$, $p$ and $q$ with respect to their functional variable is required in Theorems \ref{teo:fun1} and \ref{teo:fun2}, since the fixed point theorem of Heikkil\"a and Lakshmikantham only requires the monotonicity of the involved operators.
\end{remark}

As we mentioned at the beginning of the section, our existence proof relies on a fixed point theorem due to Heikkil\"a and Lakshmikantham, based on chains of iterations, which we proceed to define. Let $[\alpha,\beta]$ be a nonempty order interval in $AC(I)$ and let $G:[\alpha,\beta] \longrightarrow [\alpha,\beta]$ be a nondecreasing mapping. The well--ordered chain of $G$--iterations of $\alpha$ is the unique well--ordered chain $C$ in $[\alpha,\beta]$ (i.e., every nonempty subset of $C$ has a minimum) such that
$$\gamma \in C \Leftrightarrow \gamma=\sup\left(\{\alpha\}\cup G(\{\phi \in C \, : \, \phi \le  \gamma, \, \phi \neq \gamma\})\right).$$
Dually, the inversely well--ordered chain of $G$--iterations of $\beta$ is the unique inversely well--ordered chain $D$ in $[\alpha,\beta]$ (i.e., every nonempty subset of $D$ has a maximum) such that
$$\gamma \in D \Leftrightarrow \gamma=\inf\left(\{\beta\}\cup G(\{\phi \in D \, : \, \phi \ge  \gamma, \, \phi \neq \gamma\})\right).$$
\begin{theorem}[{\cite[Theorem 1.4.7]{hela}}]
\label{teoG}
Given a nonempty order interval $[\alpha,\beta]$ in $AC(I)$ and a nondecreasing mapping $G:[\alpha,\beta] \longrightarrow [\alpha,\beta]$, assume there is $v \in AC(I)$ such that
\begin{equation}
\label{hl1}
|Gx(s)-Gx(t)| \le |v(s)-v(t)| \quad \mbox{for $x \in [\alpha,\beta]$, $s,t \in I$.}
\end{equation}
Then the well--ordered chain of $G$ iterations of $\alpha$ has the maximum $x_*$, the inversely well--ordered chain of $G$--iterations of $\beta$ has the minimum $x^*$, and
\begin{equation}
\label{hl}
x_*=\min \{ x \, : \, Gx \le x \}, \quad x^*=\max \{ x \, : \, x \le Gx  \}.
\end{equation}
In particular, $x_*$ and $x^*$ are the extremal fixed points of $G$.
\end{theorem}

We shall also use the essential limits of $f$ with respect to its second and third variables, that is,
$$
\underset{(u,v) \to (x,y)}{{\rm ess\, lim \,inf}} \, f(t,u,v,\gamma)=\sup_{\rho>0} \underset{0<\|(u,v)-(x,y)\|<\rho}{{\rm ess \,inf}} \, f(t,u,v,\gamma),
$$
and the essential limit superior, which is defined analogously. If $f_\gamma$ satisfies condition $(i)$, these essential limits coincide with the functions $f_*$ and $f^*$ in \eqref{fest} corresponding to $f_\gamma$ (see \cite[Lemma 2.2]{pr2}).

We are now in a position to state and prove the main theorems of this section, concerning the existence of extremal solutions for problems \eqref{P1fun} and \eqref{P2fun}. 
\begin{theorem}\label{teo:fun1}
Let $h:\mathbb{R}\rightarrow\mathbb{R}$ be continuous and nondecreasing, and let $k:\mathbb{R}^4\times{\cal C}(I)\rightarrow\mathbb{R}$. Assume that problem $(\widetilde P_1)$ has a lower solution $\alpha$ and an upper solution $\beta$ such that $\alpha\le\beta$ on $I$, and that the following conditions hold:
\begin{enumerate}
\item[(a)] For a.a. $t\in I$, all $x\in[\alpha(t),\beta(t)]$ and all $y\in\mathbb R$, the mapping $\gamma\in[\alpha,\beta]\longmapsto f(t,x,y,\gamma)$ is nondecreasing;
\item[(b)] For a.a. $t\in I$ and all $(x,y,\gamma)\in\mathbb R^2\times[\alpha,\beta]$ we have
$$
\underset{(u,v) \to (x,y)}{{\rm ess\, lim \,inf}} \, f(t,u,v,\gamma) \le f(t,x,y,\gamma) \le \underset{(u,v) \to (x,y)}{{\rm ess\, lim \,sup}} \, f(t,u,v,\gamma);
$$
\item[(c)] There exist $\varepsilon>0$, $\theta\in C([0,\infty),(0,\infty))$ and $M>0$ satisfying \eqref{nagu}, with $r$ as in $(H_1)$, such that, for every $\gamma\in[\alpha,\beta]$, the function $f_\gamma$ satisfies conditions $(i)$, $(ii)$ and $(iii)$, $|f_\gamma(t,x,y)|\le\theta(|y|)$ for a.a. $t\in I$ and all $x,y\in\mathbb R$ with $\alpha(t)-\varepsilon\le x\le\beta(t)+\varepsilon$, and condition $(H_\tau)$ holds for $f_\gamma$ with $\alpha$, $\beta$ and $M$;
\item[(d)] For every $\gamma\in[\alpha,\beta]$, the function $k_\gamma$ is continuous and satisfies \eqref{condK} and, for all $(x,y,z,w)\in\mathbb R^4$, the mapping $\gamma\in[\alpha,\beta]\longmapsto k(x,y,z,w,\gamma)$ is nondecreasing.
\end{enumerate}
Then, problem $(\widetilde P_1)$ has the extremal Carath\'eodory--Filippov solutions between $\alpha$ and $\beta$. Moreover, any Carath\'eodory--Filippov solution $x\in[\alpha,\beta]$ of $(\widetilde P_1)$ satisfies $|x'(t)|\le M$ for all $t\in I$, where $M$ is given by (c).
\begin{proof}
The proof relies on the monotone iterative technique of Heikkil\"a and Lakshmikantham, as in \cite[Theorem 5.2]{ropa2}, applied separately to the least and to the greatest solutions of the problems $(P_1^\gamma)$.

Let $\gamma\in[\alpha,\beta]$. By conditions (a) and (d), Lemma \ref{lem:lufun} ensures that $\alpha$ and $\beta$ satisfy the boundary requirements and the differential inequalities \eqref{alphanlp} and \eqref{betanlp} of a lower and an upper solution of $(P_1^\gamma)$. Moreover, since $f_\gamma$ satisfies condition $(i)$ by (c), condition (b) and \cite[Lemma 2.2]{pr2} imply that $\alpha$ and $\beta$ satisfy \eqref{condalpha} and \eqref{condbeta} with $f$ replaced by $f_\gamma$. Hence, $\alpha$ and $\beta$ are lower and upper solutions of $(P_1^\gamma)$ in the sense of Definition \ref{defalf} and, by (c) and (d), Theorem \ref{teo:P1} applies to problem $(P_1^\gamma)$. Therefore, we can define two mappings $G_*,G^*:[\alpha,\beta]\longrightarrow[\alpha,\beta]$ such that, for each $\gamma\in[\alpha,\beta]$, $G_*\gamma$ and $G^*\gamma$ are, respectively, the least and the greatest Carath\'eodory--Filippov solutions of $(P_1^\gamma)$ between $\alpha$ and $\beta$. Moreover, since the Nagumo condition in (c) does not depend on $\gamma$, Theorem \ref{teo:P1} ensures that $|(G_*\gamma)'(t)|\le M$ and $|(G^*\gamma)'(t)|\le M$ for all $t\in I$ and all $\gamma\in[\alpha,\beta]$, so both mappings satisfy the assumption in Theorem \ref{teoG} with $v(t)=Mt$.

Let us show that $G^*$ is nondecreasing. Let $\gamma_1,\gamma_2\in[\alpha,\beta]$ be such that $\gamma_1\le\gamma_2$, and let $y_1=G^*\gamma_1$. Since $y_1\in[\alpha,\beta]$, condition (a) yields
$$
-y_1''(t)=f(t,y_1(t),y_1'(t),\gamma_1)\le f(t,y_1(t),y_1'(t),\gamma_2)\quad\text{for a.a. $t\in I$.}
$$
Moreover, $y_1(b)=h(y_1(a))$ and, since $k$ is nondecreasing in its last variable by (d), we have
$$
0=k(y_1(a),y_1(b),y_1'(a),y_1'(b),\gamma_1)\leq k(y_1(a),y_1(b),y_1'(a),y_1'(b),\gamma_2).
$$
Furthermore, since $f_{\gamma_2}$ satisfies condition $(i)$ by (c), condition (b) ensures that $y_1$ satisfies \eqref{condalpha} with $f$ replaced by $f_{\gamma_2}$. Hence, $y_1$ is a lower solution of $(P_1^{\gamma_2})$ such that $y_1\le\beta$ on $I$. Since $\alpha\le y_1$, the Nagumo condition in (c) for $f_{\gamma_2}$ also holds with $\alpha$ replaced by $y_1$ (see the argument in Remark \ref{rem:nagu}), and so does condition $(H_\tau)$ for $f_{\gamma_2}$, because $[y_1(t),\beta(t)]\subset[\alpha(t),\beta(t)]$ for all $t\in I$. Thus, Theorem \ref{teo:P1} ensures that $(P_1^{\gamma_2})$ has a Carath\'eodory--Filippov solution between $y_1$ and $\beta$ which, by definition of $G^*$, is not greater than $G^*\gamma_2$. Therefore, $G^*\gamma_1=y_1\le G^*\gamma_2$.

Analogously, if $\gamma_1\le\gamma_2$ and $y_2=G_*\gamma_2$, then condition (a) yields $-y_2''(t)=f(t,y_2(t),y_2'(t),\gamma_2)\ge f(t,y_2(t),y_2'(t),\gamma_1)$ for a.a. $t\in I$, condition (d) yields
$$
k(y_2(a),y_2(b),y_2'(a),y_2'(b),\gamma_1)\le k(y_2(a),y_2(b),y_2'(a),y_2'(b),\gamma_2)=0,
$$
and condition (b) ensures that $y_2$ satisfies \eqref{condbeta} with $f$ replaced by $f_{\gamma_1}$. Hence, $y_2$ is an upper solution of $(P_1^{\gamma_1})$ such that $\alpha\le y_2$, so $(P_1^{\gamma_1})$ has a Carath\'eodory--Filippov solution between $\alpha$ and $y_2$, and then $G_*\gamma_1\le G_*\gamma_2$.

Now, Theorem \ref{teoG} applied to $G_*$ and $G^*$ yields
$$
x_*=\min\{\gamma\in[\alpha,\beta]\,:\,G_*\gamma\le\gamma\}\quad\text{and}\quad x^*=\max\{\gamma\in[\alpha,\beta]\,:\,\gamma\le G^*\gamma\},
$$
which satisfy $G_*x_*=x_*$ and $G^*x^*=x^*$. In particular, $x_*$ is a Carath\'eodory--Filippov solution of $(P_1^{x_*})$ and $x^*$ is a Carath\'eodory--Filippov solution of $(P_1^{x^*})$, that is, both are Carath\'eodory--Filippov solutions of $(\widetilde P_1)$ between $\alpha$ and $\beta$. Finally, if $x\in[\alpha,\beta]$ is a Carath\'eodory--Filippov solution of $(\widetilde P_1)$, then it is a Carath\'eodory--Filippov solution of $(P_1^x)$ between $\alpha$ and $\beta$, so $G_*x\le x\le G^*x$ and, consequently, $x_*\le x\le x^*$. Moreover, Theorem \ref{teo:P1} applied to $(P_1^x)$ yields $|x'(t)|\le M$ for all $t\in I$.
\end{proof}
\end{theorem}
The same arguments, now based on Theorem \ref{teo:P2}, lead to the analogous result for problem $(\widetilde P_2)$. Notice that, in this case, the boundary functions are assumed to be nonincreasing in their last variable (see Remark \ref{rem:monfun}).

\begin{theorem}\label{teo:fun2}
Let $p,q:\mathbb{R}^2\times{\cal C}(I)\rightarrow\mathbb{R}$. Assume that problem $(\widetilde P_2)$ has a lower solution $\alpha$ and an upper solution $\beta$ such that $\alpha\le\beta$ on $I$, that conditions (a), (b) and (c) in Theorem \ref{teo:fun1} hold and that:
\begin{itemize}
    \item[(d')] For every $\gamma\in[\alpha,\beta]$, the functions $p_\gamma$ and $q_\gamma$ are continuous and satisfy \eqref{condPQ} and, for all $(x,y)\in\mathbb R^2$, the mappings $\gamma\in[\alpha,\beta]\longmapsto p(x,y,\gamma)$ and $\gamma\in[\alpha,\beta]\longmapsto q(x,y,\gamma)$ are nonincreasing.
\end{itemize}

Then, problem $(\widetilde P_2)$ has the extremal Carath\'eodory--Filippov solutions between $\alpha$ and $\beta$. Moreover, any Carath\'eodory--Filippov solution $x\in[\alpha,\beta]$ of $(\widetilde P_2)$ satisfies $|x'(t)|\le M$ for all $t\in I$, where $M$ is given by (c).
\begin{proof}
Let $\gamma\in[\alpha,\beta]$. By conditions (a) and (d'), Lemma \ref{lem:lufun} ensures that $\alpha$ and $\beta$ satisfy the boundary requirements and the differential inequalities of a lower and an upper solution of $(P_2^\gamma)$ and, as in the proof of Theorem \ref{teo:fun1}, condition (b) ensures that they also satisfy \eqref{condalpha} and \eqref{condbeta} with $f$ replaced by $f_\gamma$. Hence, $\alpha$ and $\beta$ are lower and upper solutions of $(P_2^\gamma)$ in the sense of Definition \ref{defalf2} and, by (c) and (d'), Theorem \ref{teo:P2} applies to $(P_2^\gamma)$. Thus, we can define $G_*,G^*:[\alpha,\beta]\longrightarrow[\alpha,\beta]$ as in the proof of Theorem \ref{teo:fun1}, with $(P_1^\gamma)$ replaced by $(P_2^\gamma)$.

The only difference with respect to the proof of Theorem \ref{teo:fun1} lies in the boundary conditions when proving that $G_*$ and $G^*$ are nondecreasing. Let $\gamma_1,\gamma_2\in[\alpha,\beta]$ be such that $\gamma_1\le\gamma_2$, and let $y_1=G^*\gamma_1$ and $y_2=G_*\gamma_2$. Since $p$ and $q$ are nonincreasing in their last variable by (d'), we have
$$
p(y_1(a),y_1'(a),\gamma_2)\le p(y_1(a),y_1'(a),\gamma_1)=0,\qquad q(y_1(b),y_1'(b),\gamma_2)\le q(y_1(b),y_1'(b),\gamma_1)=0,
$$
and
$$
p(y_2(a),y_2'(a),\gamma_1)\ge p(y_2(a),y_2'(a),\gamma_2)=0,\qquad q(y_2(b),y_2'(b),\gamma_1)\ge q(y_2(b),y_2'(b),\gamma_2)=0.
$$
Together with conditions (a) and (b), this shows that $y_1$ is a lower solution of $(P_2^{\gamma_2})$ and $y_2$ is an upper solution of $(P_2^{\gamma_1})$, both in the sense of Definition \ref{defalf2}. The rest of the proof is identical to that of Theorem \ref{teo:fun1}, using Theorem \ref{teo:P2} instead of Theorem \ref{teo:P1}.
\end{proof}
\end{theorem}

\subsection{An example}
We close this paper with an application of Theorem \ref{teo:fun1} to a generalized version of the problem considered in Section \ref{sec:exnl}, which involves a delay in the differential equation and a three-point boundary condition. Let $\delta>0$, $\sigma\in(0,1)$ and $\mu>9/16$ be fixed, and consider the following functional boundary value problem
\begin{equation}\label{exfun}
\left\{
\begin{array}{ll}
-x''(t) = -e(t)-2x(t)+c(t,x(t),x'(t))\,x'(t)+\dfrac12\, x\big((t-\sigma)^+\big) \quad \text{for a.a. } t \in I=[0,1],\\
x'(0)+\dfrac1{10}\,x\big(\tfrac12\big)=(x'(1))^3,\\
x(1) = \arctan(x(0)),
\end{array}
\right.
\end{equation}
where $e$ and $c$ are as in Section \ref{sec:exnl} and $s^+=\max\{s,0\}$ for $s\in\mathbb R$. Problem \eqref{exfun} is problem \eqref{P1fun} with $h(x)=\arctan(x)$, $k(x,y,z,w,\gamma)=z-w^3+\gamma(1/2)/10$ and
$$
f(t,x,y,\gamma)=-e(t)-2x+c(t,x,y)\,y+\frac12\,\gamma\big((t-\sigma)^+\big) \quad\text{for $(t,x,y,\gamma)\in I\times\mathbb R^2\times{\cal C}(I)$.}
$$

Let us check that the assumptions of Theorem \ref{teo:fun1} are satisfied taking
$$
\alpha(t)=-1+\left(1-\frac\pi4\right)t \quad\text{and}\quad\beta(t)=-\alpha(t), \qquad t\in I.
$$
In the following, we denote by $g(t,x,y)=-e(t)-2x+c(t,x,y)\,y$ the right-hand side of the differential equation in Section \ref{sec:exnl}, so that $f(t,x,y,\gamma)=g(t,x,y)+\gamma((t-\sigma)^+)/2$. Notice that $-1\le\alpha\le\gamma\le\beta\le1$ on $I$ for every $\gamma\in[\alpha,\beta]$.

First, as shown in Section \ref{sec:exnl}, we have $\alpha(1)=\arctan(\alpha(0))$ and $\beta(1)=\arctan(\beta(0))$. In addition, $\alpha(1/2)=-\beta(1/2)=-1/2-\pi/8$ and, since $(1-\pi/4)-(1-\pi/4)^3>0.2$ and $(1/2+\pi/8)/10<0.09$,
$$
k(\alpha(0),\alpha(1),\alpha'(0),\alpha'(1),\alpha)=\left(1-\frac\pi4\right)-\left(1-\frac\pi4\right)^3-\frac1{10}\left(\frac12+\frac\pi8\right)>0
$$
and $k(\beta(0),\beta(1),\beta'(0),\beta'(1),\beta)=-k(\alpha(0),\alpha(1),\alpha'(0),\alpha'(1),\alpha)<0$, so $\alpha$ and $\beta$ satisfy the boundary requirements in Definition \ref{def:lufun}. Moreover, the computations in Section \ref{sec:exnl} yield $g(t,\alpha(t),\alpha'(t))\ge\pi/4$ and $g(t,\beta(t),\beta'(t))\le-\pi/4$ for all $t\in I$, so
$$
f(t,\alpha(t),\alpha'(t),\alpha)\ge\frac\pi4-\frac12>0=-\alpha''(t) \quad\text{and}\quad f(t,\beta(t),\beta'(t),\beta)\le-\frac\pi4+\frac12<0=-\beta''(t)
$$
for all $t\in I$. Hence, $\alpha$ and $\beta$ are, respectively, a lower and an upper solution of \eqref{exfun}.

Condition (a) holds trivially because the coefficient of the last summand in $f$ is positive, so $\gamma_1\le\gamma_2$ implies $f(t,x,y,\gamma_1)\le f(t,x,y,\gamma_2)$ for all $(t,x,y)\in I\times\mathbb R^2$. Similarly, condition (d) holds because, for each $\gamma\in[\alpha,\beta]$, the function $k_\gamma(x,y,z,w)=z-w^3+\gamma(1/2)/10$ is continuous and satisfies \eqref{condK}, and $k$ is nondecreasing in its last variable, since the coefficient of $\gamma(1/2)$ is positive.

For condition (b), notice that the last summand in $f$ does not depend on $(x,y)$, so it suffices to check that, for all $t\in I$ and $(x,y)\in\mathbb R^2$,
$$
\underset{(u,v) \to (x,y)}{{\rm ess\, lim \,inf}} \, g(t,u,v) \le g(t,x,y) \le \underset{(u,v) \to (x,y)}{{\rm ess\, lim \,sup}} \, g(t,u,v).
$$
Since $g$ satisfies condition $(i)$ (see Section \ref{sec:exnl}), these essential limits coincide with the functions $g_*$ and $g^*$ defined as in \eqref{fest} with $f$ replaced by $g$ (see \cite[Lemma 2.2]{pr2}), so it is equivalent to check that
$$
g_*(t,x,y)\le g(t,x,y)\le g^*(t,x,y).
$$
This is clear if $(x,y)\notin N(t)$, with $N(t)$ as in \eqref{ndisnl}, and also if $y=0$, because in both cases $g(t,\cdot,\cdot)$ is continuous at $(x,y)$ (notice that $|c(t,u,v)\,v|\le2|v|$). Assume now that $(x,y)\in N(t)$ and $y\neq0$. Then $\delta^{-1}(y^2/2-x^2-\mu t)=n$ for some $n\in\mathbb Z$, so $c(t,x,y)=1$ and $g(t,x,y)=-e(t)-2x+y$. Moreover, for $s\neq0$ small enough we have
$$
\frac1\delta\left(\frac{(y+s)^2}{2}-x^2-\mu t\right)=n+\frac{2ys+s^2}{2\delta}\in(n-1,n+1)\setminus\{n\},
$$
so $(x,y+s)\notin N(t)$, and $c(t,x,y+s)\to2$ as $s\to0$ with $ys<0$, while $c(t,x,y+s)\to1$ as $s\to0$ with $ys>0$. Therefore,
$$
g_*(t,x,y)\le-e(t)-2x+\min\{y,2y\}\le g(t,x,y)\le-e(t)-2x+\max\{y,2y\}\le g^*(t,x,y).
$$

Now, for condition (c), fix $\gamma\in[\alpha,\beta]$. Since the last summand in $f_\gamma(t,x,y)=f(t,x,y,\gamma)$ does not depend on $(x,y)$, for each $t\in I$ the function $f_\gamma(t,\cdot,\cdot)$ is continuous on $\mathbb R^2\setminus N(t)$, so condition $(i)$ is satisfied. Now, for each fixed $(x_0,y_0)\in\mathbb R^2$, the mapping $t\mapsto f_\gamma(t,x_0,y_0)$ is measurable, because so is $t\mapsto g(t,x_0,y_0)$ and $t\mapsto\gamma((t-\sigma)^+)$ is continuous. Moreover, as was checked in Section \ref{sec:exnl}, the set $\{t\in I\,:\,(x_0,y_0)\in N(t)\}$ is finite, so condition $(ii)$ follows from Remark \ref{rem:ii}(a). Lastly, condition $(iii)$ holds with $\psi_r(t)=3/2+4r$, since $|\gamma|\le1$ on $I$. Notice that we do not need to check directly that $\alpha$ and $\beta$ are lower and upper solutions of $(P_1^\gamma)$, since this follows from Lemma \ref{lem:lufun} and condition (b), as shown in the proof of Theorem \ref{teo:fun1}.

As for the Nagumo condition, take $\varepsilon=1/4$ in (c), so that $|x|\le5/4$ whenever $\alpha(t)-\varepsilon\le x\le\beta(t)+\varepsilon$. Thus, defining $\theta(s)=4+2s$ for $s\in[0,\infty)$, we have that
$$
|f(t,x,y,\gamma)|\le\theta(|y|) \quad\text{for all $t\in I$, $\gamma\in[\alpha,\beta]$ and $(x,y)\in\mathbb R^2$ with $|x|\le5/4$.}
$$
As in Section \ref{sec:exnl}, $r=1+\pi/4$ and $\max_{t\in I}\beta(t)-\min_{t\in I}\alpha(t)=2$, so condition \eqref{nagu} reduces to
$$
\int_{1+\pi/4}^M\dfrac{s}{4+2s}\,ds>2 \Leftrightarrow M>7.6588...,
$$
and $M=7.7$ is a valid Nagumo constant, which does not depend on $\gamma$.

It only remains to check that the transversality condition $(H_\tau)$ holds for $f_\gamma$. Since the discontinuity sets are the same as in Section \ref{sec:exnl}, we take again ${\cal C}=\{1\}$, $[a_1,b_1]=I$, $A_1=\delta \mathbb Z$ and
$$\tau_1(t,x,y)=\frac{y^2}{2}-x^2-\mu t \quad\text{for all $(t,x,y) \in I \times \mathbb R^2$.}$$
Arguing as in that example, any $-z\in[f_*(t,x,y,\gamma),f^*(t,x,y,\gamma)]$ can be written as $-z=-e(t)-2x+\lambda y+\gamma((t-\sigma)^+)/2$ for some $\lambda\in[1,2]$. Hence, since $|e(t)-\gamma((t-\sigma)^+)/2|\le3/2$, we have
\begin{align*}
\nabla\tau_1(t,x,y)\cdot(1,y,z)&=-\left(\lambda y^2-\left(e(t)-\frac12\gamma((t-\sigma)^+)\right)y+\mu\right)\\
&\le-\left(\left(|y|-\frac34\right)^2+\mu-\frac{9}{16}\right)<0,
\end{align*}
because $\mu>9/16$. Thus, \eqref{trans} holds for $f_\gamma$, for every $\gamma\in[\alpha,\beta]$.

Therefore, Theorem \ref{teo:fun1} ensures that problem \eqref{exfun} has the extremal Carath\'eodory--Filippov solutions between $\alpha$ and $\beta$, and that any Carath\'eodory--Filippov solution $x$ of \eqref{exfun} between $\alpha$ and $\beta$ satisfies $|x'(t)|\le7.7$ for all $t\in I$.

\section*{Acknowledgements}
This work was partially supported by the Spanish State Research Agency (AEI) under grant PID2025-169849NB-I00. Paula V\'azquez-Garc\'ia is funded by Xunta de Galicia through the fellowship grant ED481A-2026-091.

\end{document}